\documentclass{article}
\usepackage[T1]{fontenc}
\usepackage{lmodern}
\usepackage[utf8,latin1]{inputenc}
\usepackage{latexsym}                 
\usepackage{color}                 
\usepackage{amssymb}
\usepackage{amsmath}
\usepackage{amsthm}
\usepackage{graphicx}
\usepackage{hyperref}
\usepackage{verbatim}
\usepackage{mathptmx}      
\usepackage{bm}
\usepackage[section]{placeins}
\def\biglf{\par\bigskip\noindent} 
\newcommand{\N}{\ensuremath{\mathbb{N}}}
\def\M{Mat\'ern{ }\relax}
\newcommand{\eq}{\end{equation}}
\def\Pmd{\ensuremath{\mathbb{P}}{_m^d}} 
\newcommand{\R}{\ensuremath{\mathbb{R}}}
\def\Xn{X_n=\{x_1,\ldots,x_n\}}
\def\boa{\mathbf{a}}	
\def\fa{\hbox{ for all }}
\def\bob{\mathbf{b}}	
\def\bo0{\mathbf 0}
\def\boc{\mathbf{c}}
\def\boE{\mathbf{E}}	
\def\boP{\mathbf{P}}	
\def\boK{\mathbf{K}}	
\def\calm{\mathcal{M}}
\def\calh{\mathcal{H}}
\def\calf{\mathcal{F}}
\def\bof{\mathbf{f}}	
\def\bop{\mathbf{p}}	
\def\boId{\mathbf{Id}}	
\def\boV{\mathbf{V}}	

\def\eref#1{(\ref{#1}%
)}
\def\RSref#1{\ref{#1}%
}
\def\RSlabel#1{\label{#1}%
}
\def\RScite#1{\cite{#1}%
}
\newcommand{\bql}[1]{%
\begin{equation}\label{#1}%
}
\newtheorem{Definition}{Definition}

\newtheorem{Theorem}{Theorem}
\newtheorem{Corollary}{Corollary}

\def\Pmdo{\Pmd^\perp}
\begin{document}
\begin{center}
{\bf A Note on Polyharmonic Kernels and Their Random Fields}

~

R. Schaback

~

~
Version of \today
\end{center}
{\bf Abstract}: Interpolation by polyharmonic kernels has
the big advantage of translational,
rotational, and dilational invariance, and this paper connects it to
Kriging as a best unbiased linear predictor by supplying the required
nondeterministic background.
Polyharmonic kernels cannot be covariances of random fields, but this can be 
bypassed constructively,  bottom-up from the
deterministic interpolation/Kriging algorithm. The kernels are 
modified by introducing a general projector onto polynomials to become
unconditionally positive semidefinite
and to have an expansion into Newton basis functions. These expansions can be
randomized by independent samples of countably many 
standardized second-order random variables. This defines
random fields whose covariance functions are the modified kernels,
and paths thereof are random functions sampling the random fields. 
The results solve the posed problem,
but depend on the chosen projector. This note works for
all projectors, not just the standard ones based on interpolation
on minimal unisolvent point sets. Using discrete least-squares
projectors is much closer to Kriging
and does not generate random functions with fixed zeros.
Only their projections to polynomials are zero almost surely. 
A variety of numerical examples illustrates the results. 
\section{Introduction}\RSlabel{SecInt}
Unconditionally positive definite kernels are the core of
the rapidly expanding research field of kernel-based methods,
ranging
from Spatial Statistics via Machine Learning to Meshless Methods for solving
Partial Differential equations \RScite{cressie:1993-1,wackernagel:2003-1,
scheuerer-et-al:2013-1,fasshauer-mccourt:2015-1,
  schaback-wendland:2006-1}.  If the kernels are
{\em radial basis functions} (RBFs), they lead to translational and rotational
invariance properties of all their applications.
\biglf
{\em Conditionally } positive definite (CPD) kernels play a minor role.
They are usually not bell-shaped, grow towards infinity
and are no covariance kernels of random
fields. Furthermore, they have no Mercer expansions \RScite{mercer:1909-1}
and it is not straightforward to characterise the spaces in which they
have a ``reproduction'' property. 
\biglf
But {\em polyharmonic} kernels are special radial cases that
lead to an additional dilation-invariance \RScite{iske:2003-2,iske:2004-2}
of interpolation or Kriging up to factors. 
This is computationally very helpful
when kernel scaling raises problems \RScite{larsson-schaback:2023-1},
with a  vast literature on  kernel scaling in the background.
They also allow scale-independent calculations of optimal differentiation
formulas in Sobolev spaces  \RScite{davydov-schaback:2019-1}.
They depend on an {\em order} $q\in \N$ of 
and come in two versions: on spaces of odd dimensions $d$ as {\em powers}
$r^{2q-d}$ and as {\em thin-plate splines} $r^{2q-d}\log(r)$ for even
dimensions $d$.  Finally, they have a strong connection to
``{\em associated}'' \M kernels that have wide applications
\RScite{porcu-et-al:2024-1} in Probability and Statistics.
This is another reason to strive for modifications of
polyharmonic kernels that make them useful as covariance functions.
\biglf
It turns out that this can be done bottom-up from the deterministic
side, building on interpolation by CPD kernels. This includes providing
expansions of CPD kernels into Newton basis functions and using these for
defining random fields and calculating random functions as paths thereof.  
By \RScite{porcu-schaback:2026-2}, this is the natural way to arrive at random
fields and random functions when starting from kernels.
\biglf
On the side, the probabilistic notions of ``{\em trend}''
``{\em representation},'' and ``{\em intrinsic
  random functions}'' \RScite{matheron:1973-1}  will get their 
deterministic meaning.
\biglf
Section \RSref{SecBas} starts with the necessary notation of
conditionally positive definite functions and the most important examples,
polyharmonic kernels. They require fixing
a space $\Pmd$ of $d$-variate polynomials of order (= degree+1)
$m$, and ``{\em unisolvent}'' point sets $X\subset\R^d$ on which interpolation
or approximation by $\Pmd$ is uniquely solvable. In the nondeterministic
literature, these polynomials care for what is called a ``trend'',
deserving special attention. 
\biglf
The mathematical background of CPD kernels follows in
Section \RSref{SecTheNew}, in a very short form. To avoid early
restrictions to special cases, the presentation is kept fairly general,
shedding some light on the notion of ``trend''.
\biglf
The standard pointwise definition of
conditionally positive definite kernel does not lead to useful covariances, and
therefore a modification is needed that requires projectors onto polynomials.
These projectors come in two forms:
\begin{itemize}
\item If they are based on polynomial {\em interpolation}, they lead to
  covariance functions that are conditioned to a minimal unisolvent
  set of points,
  and interpolation on
  that set separates a polynomial {\em trend} from the kernel-determined
  theory. This is the standard way treated by the literature
  \RScite{matheron:1973-1,
    buhmann:2003-1, wendland:2005-1,fasshauer-mccourt:2015-1}.
\item Projectors based on {\em approximation} are more general,
  and they do not lead to conditioning on points.
  The most important example is the polynomial least-squares
  projector behind interpolation and Kriging, and it deserves more attention. 
\end{itemize} 
In both cases, there is a kernel modification,
called a kernel {\em representation} in \RScite{matheron:1973-1},
that is a conditionally
positive semidefinite kernel and allows
interpretation as a covariance function, conditioned or not.
It is admissible for calculation of expansions into Newton
basis functions in Section
\RSref{SecNewExp}. By  \RScite{porcu-schaback:2026-2} this opens the way
to define random fields and calculate paths thereof as random functions,
see Section \RSref{SecRanFun} on Sampling.
\biglf
The numerical examples of Section \RSref{SecNumExp} require
selections of unisolvent point sets, and two algorithms are proposed.
The first uses the associated \M kernels at large scales, and the other
uses a translation- rotation- and dilation-invariant paolynomial kernel
linked to discrete polynomial approximation in $L_2$.
Both yield Newton basis functions that can be combined into
the modified polyharmonic kernels provided by Section \RSref{SecTheNewPolPro}.
\biglf
The examples cover the two approaches via interpolation and approximation,
and arrive at random functions as paths of the associated random fields.
A section on conclusions and open problems concludes the paper. 
\section{Basics of CPD Kernels}\RSlabel{SecBas}
Since polyharmonic kernels are special cases of
conditionally positive definite
kernels, we start with the latter. But the 
literature on CPD kernels \RScite{schoenberg:1938-1,schoenberg:1938-3}
has many ways to handle 
them, e.g. via ``base points'' (Schoenberg) or generalized Fourier transforms
\RScite{buhmann:2003-1, wendland:2005-1} or ``representations''
\RScite{matheron:1973-1}. Because of the invariance
properties of interpolation or Kriging \RScite{iske:2003-2,iske:2004-2},
we shall stay close to the latter. Technical details are left to
the comprehensive literature
\RScite{schaback:1997-3,
buhmann:2003-1,wendland:2005-1,fasshauer-mccourt:2015-1} on kernels.
\subsection{Unisolvency and Moment Conditions}\RSlabel{SecBasUniMom}
Let $\Pmd$ be the space of $d$-variate polynomials of order
(= maximal degree+1) $m$. It has dimension $Q:={m+d\choose d}$.
\begin{Definition}\RSlabel{DefUnis}
A set $X=\Xn \subset\R^d$ is called {\em $\Pmd$-unisolvent}, if
the zero polynomial is the only one in $\Pmd$ that vanishes on $X$.
Then $n\geq Q$ must hold.
\end{Definition} 
Unisolvency is a geometric condition on point
positions. 
Point sets in $\R^2$ that are $\P_1^2$-unisolvent must contain a nondegerate
triangle, and for $\P_2^2$-unisolvency one needs at least
$Q=6$ points that are not on a
conic.
\begin{Definition}\RSlabel{DefMomCon}
Vectors $\boa=(a_1,\ldots,a_n)\in\R^n$ are said to satisfy
{\em ($m$-th order $d$-variate) zero-moment conditions on $X_n$,} if 
\bql{eqmomcon}
\displaystyle{\sum_{j=1}^na_jp(x_j)=0 \fa p\in \P_m^d.  } 
\eq
\end{Definition} 
To have nonzero vectors satisfying zero moment conditions, one needs
$n\geq Q+1$. From here on, we fix $m,\,d$, and $Q$. Unisolvency and moment
conditions
are always meant to hold with respect to $\Pmd$.
All point sets
for interpolation
  should contain a unisolvent
subset.
\biglf
We use boldface notation for vectors and matrices, and 
appropriate indices to describe their dimensions. These may be sets
or natural numbers, in a row-first fashion. 
\biglf
For moment conditions on a $\Pmd$-unisolvent set $X=\Xn\subset\R^d$,
we shall form $n\times Q$ matrices $\boP_{XQ}$ with
entries $p_k(x_j),\;x_j\in X,\,1\leq k\leq Q$ for an arbitrary
basis $p_1,\ldots,p_Q$ of $\Pmd$. These will always have rank $Q$, and 
(\ref{eqmomcon}) means $\boa_X^T\boP_{XQ}=\bo0_Q$. 
\subsection{Conditionally Positive Definite Kernels}\RSlabel{SecBasConPosDefKer}
\begin{Definition}\RSlabel{defCPD}
A symmetric function  $K\;:\;\R^d\times \R^d\to \R$ is called a
{\em conditionally positive definite kernel of order $m$ on $\R^d$},
if it has the following property:
\begin{itemize}
 \item[] For all sets $\Xn\subset\R^d$ that are $\Pmd$-unisolvent,
the kernel matrices $\boK_{XX}$ with entries
$K(x_j,x_k),\;1\leq j,k\leq n$ let the 
quadratic forms
\bql{eqaXKXXaX}
\boa_X \mapsto \boa_X^T\boK_{XX}\boa_X=\sum_{j,k=1}^{n} a_ja_kK(x_j,x_k)
\eq
be nonnegative for all vectors $\boa_X=(a_1,\ldots,a_n)^T\in\R^n$
that satisfy the moment conditions \eref{eqmomcon}. We then say that the kernel
is CPD(m), with CPD(0) being the unconditionally positive semidefinite kernels.
\end{itemize} 
\end{Definition} 
For $m=0$, the kernel matrices are positive semidefinite,
and then $K$ is an (unconditionally) positive semidefinite kernel.
If the forms \eref{eqaXKXXaX} are
{\em strictly} positive definite, the kernel $K$ is
called strictly conditionally positive
definite of order $m$ on $\R^d$.
From here on, we focus on {\em strictly}
conditional positive definite kernels.
\subsection{Examples}\RSlabel{SecBasExa}
Throughout, we consider {\em radial} kernels of the form
$$
K(x,y)=\phi(\|x-y\|_2)=\phi(r),\;r^2=\|x-y\|_2^2,\; x,y\in \R^d.
$$
\subsection{Multiquadrics}\RSlabel{SecExaMul}
In his seminal paper \RScite{micchelli:1986-1}, Charlie Micchelli
proved that {\em multiquadric} kernels
$$
\phi(r)=(1+r^2)^\beta,\,x,y\in\R^d
$$
for positive $\beta$
are conditionally positive definite of order $\max(0,\lceil\beta\rceil)$.
\subsection{Polyharmonic Kernels}\RSlabel{SecPolHarKer}
In this paper, we mainly focus on {\em polyharmonic} kernels. 
These have the additional property that their associated
interpolation problem
is not only invariant under translations and rotations. It is even 
{\em scale-invariant}, i.e. with respect to dilations, as shown by
\RScite{iske:2003-2,iske:2004-2}.
On the nondeterministic side, 
the paper \RScite{kybic-et-al:2002-1}
proves that polyharmonic kernels are required for  generalized sampling
that is invariant under translations, dilations, and rotations. However,
the applications in \RScite{kybic-et-al:2002-2} proceed via filter banks
and are not based on kernels. This paper is intended to fill the gap.
\biglf
Polyharmonic kernels depend on a positive real number $q$
with $2q>d$ and come in two cases:
\begin{itemize}
\item For $2q-d=2k,\,k\in \N$, the {\em thin-plate spline} 
$$
H_{q,d}(r)=(-1)^{q-d/2+1}r^{2q-d}\log(r)=(-1)^{k+1}r^{2k}\log(r)
$$
is (strictly) conditionally positive definite of order $k+1=q-d/2+1$.
This has a long history going back to early papers
\RScite{duchon:1976-1,duchon:1978-1,duchon:1979-1} of Duchon.  It is mainly used
for even space dimensions $d$ and integer $q$.  
\item For $2q-d \notin 2\N$, the {\em power kernel}
$$
H_{q,d}(r)=(-1)^{\lfloor q-d/2 \rfloor +1}r^{2q-d}
$$
is strictly conditionally positive definite of order   $\lceil q-d/2\rceil$.
If used in even dimensions, $q$ must not be an integer.  
\end{itemize} 
We ignore constant factors here, but note that the generalized
$d$-variate Fourier
transform is of the form 
\bql{eqFTorderm}
\omega\mapsto \|\omega\|_2^{-2q}
\eq
in both cases. Since the Laplacian $\Delta$ has the generalized Fourier
transform $\omega\mapsto \|\omega\|_2^{-2}$ in all dimensions, the above kernels
are fundamental solutions of the homogeneous polyharmonic equation $\Delta^q=0$,
explaining their name, including the case $q=d=2$ where $\Delta^4u=0$
is the thin-plate equation. We do not have
to distinguish the above cases when we use \eref{eqFTorderm}, and we do not care
for details concerning fractional derivatives.
\biglf
For dilational invariance of interpolation by polyharmonic functions,
it should be noted that working on a set $hX$ and evaluating the result
in a point $hx$ is independent of $h$ up to a factor of $h^{q-d/2}$
in the error \RScite{iske:2003-2,iske:2004-2}.
This is extremely useful for error bounds. We shall use
the term {\em dilational invariance} in this way. 
\biglf
Up to factors, 
$$
\omega\mapsto (1+\alpha^2\|\omega\|_2^2)^{-q}
=\alpha^{-2q}(\alpha^{-2}+\|\omega\|_2^2)^{-q}
$$
is the behaviour of the $d$-variate
Fourier transform of the \M{} kernel
$$
\calm_{q-d/2,\alpha}(r)=
\left(\dfrac{r}{\alpha}\right)^{q-d/2}K_{q-d/2}(r/\alpha)
$$
in the notation of \RScite{porcu-et-al:2024-1}.
In this sense, the \M{} kernels regularize the polyharmonic kernels
for large $\alpha$,
and the latter arise as limits of \M{} kernels for $\alpha\to\infty$.
But there is another connection. 
If a \M{} kernel
$\calm_{q-d/2}(r)$
is expanded into a series in $r$, the low-order terms are of
even order until the polyharmonic kernel $H_{q,d}$ occurs as the first
nontrivial term \RScite{davydov-schaback:2019-1}. Roughly, the
polyharmonic kernels are \M{} kernels with lower- and higher-order terms
stripped off in their expansions into powers of $r$. For these reasons,
we call \M{} kernels $\calm_{q-d/2,\alpha}(r)$ {\em associated }
to polyharmonic kernels $H_{q,d}$. Section \RSref{SecChoUni}
will use this association, and see
\RScite{song-et-al:2012} for details of the convergence of the associated \M
kernels to polyharmonic kernels.
Since \M kernels play a dominant role
in Spatial Statistics, it should be useful here to
explore their polyharmonic limit cases when it comes to random fields and
paths. 
\biglf
The singularity of the generalized Fourier transform at zero makes the total
integral infinite, and point evaluation functionals cannot be continuous.
While standard positive semidefinite kernels $K$ have the properties
$$
\begin{array}{rcl}
  K(x,y)&=&(K(x,\cdot),K(\cdot,y))_{\calh(K)}\\
  K(x,y)&=&(\delta_x,\delta_y)_{\calh(K)^*}\\
  f(x)&=& (f, K(x,\cdot))_{\calh(K)}\\
\end{array}
$$
on their native Hilbert space $\calh(K)$ and its dual $\calh(K)^*$,
the conditionally positive definite case needs generalizations
that will follow in \eref{eqKPixy} and \eref{eqfpiF}.
\section{Theory of CPD Kernels}\RSlabel{SecTheNew}
Here, we sketch the Hilbert space background of CPD kernels
in a a nonstandard way,
leaving various technical details to the reader and the literature.
\subsection{Equivalence Modulo Trend}\RSlabel{SecTheNewEquTre}
From a nondeterministic viewpoint, one can have a model of functions and their
data that assumes that joint data $\bof_X$
of a function $f$ on a large (unisolvent) set $X$
may contain an unknown ``trend''  $\bop_X$ coming from a
random polynomial  $p\in\Pmd$. The trend-independent part may then follow
the standard theory of being a realization of a random field
that is fully independent of the random polynomials. This is roughly
how this paper proceeds. 
\biglf
The deterministic viewpoint behind this will consider
two functions $f,\,g$ in a large
space $\calf$ of $d$-variate functions containing $\Pmd$
as ``{\em equivalent modulo $\Pmd$}'' if the difference
is in $\Pmd$. Similarly, two functionals $\lambda,\mu\in\calf'$
in the algebraic dual are {\em equivalent on $\Pmd$} 
if the difference vanishes on $\Pmd$. Then the spaces $\calf/\Pmd$
and
$$
\Pmd^\perp:=\{\lambda \in \calf'\;:\;\lambda(\Pmd)=\{0\}\}\subset\calf'
$$
are a dual pair, and if equivalence classes
are put into square brackets, $[\lambda]([f])$ makes sense
for all $\lambda\in \Pmdo$ and all $f\in\calf$, equal to
$\lambda(f)$ for all representers. Each equivalence class $[\lambda]$
for $\lambda\in \calf'$ has a unique {\em canonical}
representer $\lambda\in\Pmdo$.
\subsection{Hilbert Space for CPD Kernels}\RSlabel{SecTheNewHilSpa}
If $K$ is a CPD kernel or order $m$ on $\R^d$, the inner product
$$
(\lambda,\mu)_K=\lambda^u\mu^v K(u,v)
$$
is well defined and defines a Hilbert subspace
$$
\calf^*:=\{\lambda\in \Pmdo\;:\;\lambda^u\lambda^v K(u,v)<\infty\}
$$
of $\Pmd^\perp\subset\calf'$. Working on $\Pmdo$ means working
on equivalence classes, but the function side does not have such an easy
interpretation. 
The primal space $\calf$ defines $[f_\lambda]\in \calf$ via a
{\em canonical} representer
\bql{eqflambda}
f_\lambda(x)=\lambda^uK(u,x),\;\lambda\in \Pmdo,\;x\in\R^d,
\eq
and adds $\Pmd$ to form $[f_\lambda]$.
However, point evaluation functionals $\delta_x$ are
not continuous in the Hilbert space
because they are not in $\Pmdo$. 
Instead, all
$$
\mu(f_\lambda)=\lambda^u\mu^v K(u,v)
=(\lambda,\mu)_K,\;\lambda,\mu\in \Pmdo
$$
make sense. Then $[\mu]=0$ if $\mu(\Pmd)=\{0\}$, and $[f]=0$
if $f\in \Pmd$ for all representers of the zero equivalence classes.
This ends the straightforward Hilbert space construction, but it is not
what users expect as a ``Native Hilbert space'' for a CPD kernel.
\biglf
Going to the nondeterministic view from here would hopefully
lead to a random field $R_{\lambda}$ on all $\lambda\in \Pmdo$, with covariance
$$
cov(R_{\lambda},R_{\mu})=(\lambda,\mu)_K=\lambda^u\mu^v K(u,v),
$$
but it is mysterious what the joint distribution should be, and it is not what
Spatial Statisticians expect.
\subsection{Polynomial Projectors}\RSlabel{SecTheNewPolPro}
Assuming a linear projector $\Pi$ on $\calf$ onto $\Pmd$,
  all functionals $\lambda\in\calf'$
have the property $\lambda-\lambda\Pi\in \Pmdo$. And on the subspace 
$$
\calf_\Pi^*=\left\{\lambda\in \calf'\;:\;
\begin{array}{c}
  (\lambda-\lambda\Pi)^vK(\cdot,v)\in \calf\\
  (\lambda-\lambda\Pi,\lambda-\lambda\Pi)_K<\infty
\end{array}
\right\}
$$
there is a
pointwise defined positive semidefinite kernel
\bql{eqKPixy}
K_\Pi(x,y):=(\delta_x-\delta_x\Pi,\delta_y-\delta_y\Pi)_K=
(\delta_x-\delta_x\Pi)^u(\delta_y-\delta_y\Pi)^vK(u,v) \fa x,y\in \R^d
\eq
that could be the covariance function of a random field
$$
x\mapsto R_{[\delta_x-\delta_x\Pi]}=:R_\Pi(x)
$$
if it exists. Again, it is mysterious what the joint distribution should be.
In \RScite{matheron:1973-1}, \eref{eqKPixy} is 
called a kernel {\em representation} though it rather is a kernel
{\em extension}.
It is dependent on the chosen projector. 
\biglf
Now \eref{eqflambda} goes over to
\bql{eqflambdaPi}
f_{\lambda-\lambda\Pi}(x)=(\delta_x-\delta_x\Pi)^u(\lambda-\lambda\Pi)^vK(u,v),
\lambda\in\calf_\Pi^*,\;x\in \R^d,
\eq
defining a Hilbert space $\calf_\Pi$ of functions on $\R^d$ by closure,
with $\Pi(f_{\lambda-\lambda\Pi})=0$. This implies $\Pmd\cap\calf_\Pi=\{0\}$,
and the larger space $\Pmd+\calf_\Pi$ will be a direct sum. The CPD kernel
construction only affects $\calf_\Pi$,
and $\Pmd$ has no Hilbert space structure,
so far.
\biglf
The generalized reproduction formula then is
\bql{eqfpiF}
f(x)=\Pi(f)(x)
+(f-\Pi(f),(\delta_x-\delta_x\Pi)^uK(u,\cdot))_K,\;f\in \calf_\Pi,\,x\in \R^d,
\eq
involving an additional polynomial term. This is a split into
a kernel-independent ``trend'' and a kernel-dependent part. 
\biglf
At this point, the influence of the projector becomes apparent.
If it is interpolatory on a minimal unisolvent set $\Xi\subset\R^d$
of $Q=\dim \Pmd$ points, all functions in \eref{eqflambdaPi}
will vanish in $\Xi$. This case is dealt with in the standard literature
\RScite{matheron:1973-1,schaback:1997-3,
  buhmann:2003-1, wendland:2005-1,fasshauer-mccourt:2015-1}.
But if there is a larger unisolvent set $X$ of $n>Q$ points,
the projector can, for instance,
be  defined via optimal $\Pmd$ approximation in $L_2(X)$ arising in Kriging,
see the next paragraph.  
Values of functions \eref{eqflambdaPi} on $X$ will then have the zero
polynomial as the best $L_2(X)$ approximation, but they need not be zero.
This distinction between interpolating and approximation projectors
will arise again when it comes to random functions and paths in Section
\RSref{SecRanFun}.
\subsection{The Kriging Projector }\RSlabel{SecKriPro}
If a function $f$ has values $\bof_X\in \R^{|X|}$ on a $\Pmd$-unisolvent set $X$,
the (Kriging) interpolant is given by the standard linear system
\bql{eqKPabf}
\begin{array}{rclcl}
  \boK_{XX}\boa_X &+&\boP_{XQ}\bob_Q&=&\bof_X,\\
  \boP_{XQ}^T\boa_{X} && &=& \bo0_{Q},
\end{array} 
\eq
for $CPD(m)$ interpolation. In the notation of Section
\RSref{SecBasConPosDefKer}, $\boK_{XX}$ is the kernel matrix on $X$. 
\biglf
We separate the polynomial trend from the non-polynomial
part of the linear system \eref{eqKPabf} by introducing
$$
\boE_{XX}:=\boId_{XX}-\boP_{XQ}(\boP_{XQ}^T\boP_{XQ})^{-1}\boP_{XQ}^T,
$$
which is the linear map that takes data $\bof_X$ on $X$ and evaluates the error
of the best linear least-squares
approximation to $\bof_X$ on $X$ by polynomials from $\Pmd$.
It vanishes when the data come from polynomials in $\Pmd$,
and it is independent of the basis chosen.
For later use, we note that
\bql{eqPXxy}
P_X(x,y):=\boP_{xQ}(\boP_{XQ}^T\boP_{XQ})^{-1}\boP_{yQ}^T,\;x,y\in \R^d
\eq
is an $X$-dependent polynomial kernel connected to $L_2(X)$ approximation
by polynomials from $\Pmd$ via
\bql{eqPiXxy}
\Pi_X(f)(x)=P_X(x,X)\bof_X,\;f\in \calf,\,x\in \R^d. 
\eq
It can easily be verified that
$$
P_X(x,y)=P_{T(X)}(T(x),T(y)) \fa x,y\in \R^d
$$
holds for all bijective affine maps $T\;:\;\R^n\to\R^n$, proving
translational, rotational, and dilational invariance, like for Kriging and
interpolation itself. 
\biglf
We then (theoretically, not practically) solve the system
\bql{eqEKaEf}
\begin{array}{rcl}
  \boE_{XX}\boK_{X,X}\boa_X&=&\boE_{XX}\bof_X,\\
  \boP_{XQ}^T\boa_X&=&\bo0_{Q}
\end{array} 
\eq
that is nonsingular like \eref{eqKPabf}. Using its
unique solution $\boa_X\in\R^n$, depending only on the trend-independent
part $\boE_{XX}\bof_X$ of $\bof_X$, we set
\bql{eqbobQ}
 \begin{array}{rcl}
\bob_Q&=& (\boP_{XQ}^T\boP_{XQ})^{-1}\boP_{XQ}^T(\bof_X-\boK_{X,X}\boa_X)\\
\end{array} 
\eq
to get the solution of \eref{eqKPabf}, by elementary calculations.
\biglf
The upshot is that $\boa_X$ is trend-independent,
and $\bof_X-\boK_{XX}\boa_X$ is the residual of a trend-independent
approximation of $\bof_X$. The computed trend then is the value of the best
discrete $L_2$ approximation of that residual by polynomials.  
If the trend is evaluated on any large set $Y$, its values are
$$
\boP_{YQ}\bob_Q
=\boP_{YQ}(\boP_{XQ}^T\boP_{XQ})^{-1}\boP_{XQ}^T(\bof_X-\boK_{X,X}\boa_X)
$$
independent of the basis chosen. This
shows that the $L_2(X)$ projector used in Kriging on $X$ is
\eref{eqPXxy}, 
and it is a good candidate for use in the kernel $K_\Pi$ in \eref{eqKPixy}.
Therefore we rewrite \eref{eqKPixy} using \eref{eqPiXxy} as
the {\em modified} CPD kernel
\bql{eqKXxy}
K_X(x,y):=(\delta_x-\delta_x\Pi_X,\delta_y-\delta_y\Pi_X)_K=
(\delta_x-\delta_x\Pi_X)^u(\delta_y-\delta_y\Pi_X)^vK(u,v) 
\eq
for all $x,\,y\in\R^d$  from now on. Similarly, we use the notation
$\calf_X,\;\calf_X^*$ etc. as soon as we take the projector $\Pi_X$.
We leave other projectors for future research.
\section{Towards Random Fields}\RSlabel{SecTowRanFie}
So far, everything was deterministic. To proceed toward random fields,
expansions are introduced first, and random fields
are constructed by randomizing the expansion coefficients. 
\subsection{Expansions}\RSlabel{SecNewExp}
Under very mild conditions,
any positive semidefinite kernel $K$
has an expansion into a Newton basis 
on a compact set
$\Omega\subset \R^d$, following
\RScite{mueller-schaback:2009-1}.
It is basically equivalent to a Cholesky decomposition based on a
bi-infinite kernel matrix. 
Applied to $K$, it determines a point set
$X_\infty=\{x_1,x_2,\ldots\}\subset \Omega \subset \R^d$
and orthonormal functions
$N_1,N_2,\ldots$ in $\calf_K$ with the properties
$$
\begin{array}{rcl}
  N_j(x_k) &=& 0,\;1\leq k<j,\\
  N_j(x_j) & >& 0,\\
  K(x,y) &=& \displaystyle{\sum_{j=1}^\infty N_j(x)N_j(y),\;x,y\in \R^d   }. 
\end{array}
$$
An optimal point selection strategy picks $x_{n+1}$ to maximize 
\bql{eqKnPi}
K_{n}(x,x):=
K(x,x)-\displaystyle{\sum_{j=1}^n N_j(x)^2,\;x,y\in \R^d   }
\eq
after choosing $x_1,\ldots,x_n$. The function $K_{n}(x,x)$ is the
squared {\em Power Function} connected to the interpolation error
or Kriging residual variance at $x$ given data at $x_1,\ldots,x_n$.
This selection strategy goes back to 
\RScite{DeMarchi-et-al:2005-1} and is called the $P$-greedy
method. See \RScite{santin-haasdonk:2017-1,wenzel-et-al:2023-1} for
proofs of its asymptotic optimality. Essentially, it is a pivoted incremental
Cholesky decomposition, but written in terms of functions instead of matrices.
It was used in \RScite{mohammadi-et-al:2024-2}, along with
a truncated singular value decomposition technique, but focusing on the
interpolatory case. 
\subsection{Random Fields and Functions}\RSlabel{SecRanFun}
Here, we apply the previous section to the modified CPD kernel $K_X$
of \eref{eqKXxy}.
By \RScite{porcu-schaback:2026-2} there are random functions
\bql{eqRPiVx} 
R_{X,\boV}(x)
=\displaystyle{\displaystyle{\sum_{j=1}^\infty v_jN_j(x),\;x\in \R^d   }   } 
\eq
for independent
samples $\boV=\{v_1,v_2,\ldots\}$ of standardized second-order
random variables
$V_1,V_2,\ldots$. Their values $R_{X,\boV}(x)$ at points define a random field
$x\mapsto R_X(x)$ with covariance function $K_X(x,y),\;x,y\in\Omega$.
The random functions \eref{eqRPiVx} are the paths. This approach avoids
problems with joint distributions in the non-Gaussian case.
They need not be there in the beginning. They follow from the expansion.
Under mild conditions,
all random fields with given kernels can be written via expansions
of their kernels \RScite{porcu-schaback:2026-2}.
\biglf
Since the Newton basis functions are in the space $\calf_X$, the distinction
between interpolating and approximating projectors has a similar influence on
random fields and functions. If projectors are
interpolating on some set $\Xi$ of $Q$ points,
the random variables on $\Xi$ and the paths are zero a.s. there.
They act like a random field being conditioned to zero values on $\Xi$,
and might need another independent random field on $\Xi$.
\biglf
If e.g. approximating on a larger unisolvent set $X$, the projection
operator based on $X$ can be applied to random fields and paths,
and its image is another random field, now based  on $X$,  that is 
zero almost surely. In view of Section \eref{SecTheNewEquTre},
this could be called a ``conditioning modulo $\Pmd$''.
In both cases, there is 
independence of the polynomial trend from the kernel-dependent parts,
and it does not impose a structure on polynomials.
\subsection{Calculating Good Unisolvent Sets}\RSlabel{SecChoUni}
Working with CPD kernels on points requires a $\Pmd$-unisolvent
set of points. If a large set $X$ is given, a simple rank test
on the polynomial value matrix $\boP_{XQ}$ suffices to check
unisolvency. But this will be rarely needed in practice.
\biglf
For finding unisolvent sets,
we present two techniques here.
They start from a somewhat larger set $\Xn\subset\R^d$
with $n\geq Q$ and determine a minimal  $\Pmd$-unisolvent subset $X_Q$,
if there is any.
\biglf
The first method is tailored to polyharmonic kernels $H_{m,d}$
and uses their associated \M kernels $\calm_{m-d/2,\alpha}$ for large $\alpha$.
We simply perform a Newton basis calculation for these,
and this works even for larger sets $X$.
Though unisolvency is not guaranteed, this works fine,
and it is easy to check unisolvence of the resulting point set.
However, working with \M kernels at large scales is rather unstable,
and the calculation should be confined to fairly small sets.  
The constructed Newton basis functions are numerically
very close to polynomials.
Examples will follow in Section \RSref{SecNumExp}.
On the downside, this technique loses dilation-invariance because
it relies on the associated \M kernels. 
\biglf
The second algorithm works directly with polynomials
and is invariant under nonsingular affine transformations of points
and under any basis change in $\Pmd$.
We form the kernel matrix $\boP_{XX}$
for the polynomial projector $P_X$ of \eref{eqPXxy} and
perform a Newton basis
decomposition up to $Q$ steps. This gives a selection of $Q$ points
that are $\Pmd$-unisolvent, and a polynomial
Newton basis $N_1,\ldots,N_Q$ of $\Pmd$ with
the properties
\bql{eqNjjNjk}
\begin{array}{rcl}
  N_j(x_j) &>& 0,\;1\leq j\leq Q\\
  N_j(x_k) &=& 0,\;1\leq k<j\leq Q.
\end{array}
\eq
and
\bql{eqKQxy}
P_X(x,y)=\displaystyle{\sum_{j=1}^Q N_j(x)N_j(y)   } \fa x,y\in \R^d. 
\eq
In the context of univariate orthogonal polynomials
\RScite{nevai:1979-1}, and if undergoing a Newton expansion,
such kernels are of Christoffel-Darboux type,
with a huge literature 
\RScite{simon:2008-1}.  It is of independent interest
to study multivariate orthogonal polynomials this way, for $Q=\infty$
and $\P_\infty^d$ on fixed bounded domains $\Omega\in\R^d$.
\subsection{Extended Kernels}\RSlabel{SecExtKer}
This asks for treating polynomials similarly, by a polynomial kernel
that is added to $K_X$.
\begin{Theorem}\RSlabel{TheAddPol}
  If interpolation or Kriging is done for the kernel
  $K_X+P_X$,
  the result coincides with standard interpolation or Kriging
  in the CPD case.
\end{Theorem}
\begin{proof}
  Going back to Section \RSref{SecKriPro}, the interpolation system
  for the kernel $K_X+P_X$ on a unisolvent set $X$ is
  $$
  (\boE_{XX}\boK_{XX}\boE_{XX}
  +\boP_{XQ}(\boP_{XQ}\boP_{XQ})^{-1}\boP_{XQ}^T)\boc_X=\bof_X
  $$
  with the projector from \eref{eqPXxy} and
  $$
  \Pi_X(K(\cdot,y))(X)=\boP_{XQ}(\boP_{XQ}\boP_{XQ})^{-1}\boP_{XQ}^T\boK(X,y)
  $$
  proving $\boE_{XX}\boK_{XX}\boE_{XX}=\boK_{\Pi,XX}$. Since $\boE_{XX}$ is
  idempotent and vanishes on $\boP_{XQ}$, we get
  $\boE_{XX}\boK_{XX}\boE_{XX}\boc_X=\boE_{XX}\bof_X$ and define
  $\boa_X:=\boE_{XX}\boc_X$
  to get moment conditions $\boP_{XQ}^T\boa_X=\bo0_Q$ and the system
  \eref{eqEKaEf}. The rest follows from 
  $\bob_Q:=(\boP_{XQ}\boP_{XQ})^{-1}\boP^T_{XQ}\boc_X$.
\end{proof}
\begin{Corollary}\RSlabel{CorFullKer}
Useful covariance functions behind CPD Kriging are given by the 
{\em extended } kernel $K_X+P_X$. It is translation- rotation-,
and dilation-invariant in case of polyharmonic kernels. 
\end{Corollary}
The second statement follows from the fact that $\boE_{XX}$
and $P_X$ have all invariances, and then the invariances
of the kernel carry over to $K_X$.
\biglf
The first $Q$ Newton basis functions of the extended kernel
need not be polynomials. If users
want to sample the polynomial trend independently, they should sample $Q$
steps for $P_X$ first, get a unisolvent subset $\Xi$
of $Q$ points, take the obtained polynomial
Newton basis $N_1,\ldots,N_Q$
and then proceed with $K_\Pi$ in the interpolating mode on $\Xi$. 
\section{Computations}\RSlabel{SecNumExp}
All examples were done on  a 21x21 grid on $[-1,1]^2$ for
comparable plotting. Mainly two polyharmonic kernels were chosen:
the thin-plate spline $r^2\log r$ of order 2 with $Q=3$
and the power $r$ of order 1 with $Q=1$. The startup procedures of
Section \RSref{SecChoUni} are abbreviated as \M and $L_2(X)$.
The ``Approximation Case'' concerns $n>Q$ and uses \M startup,
while the ``Interpolation Case'' has $n=Q$ and uses both startups for
comparison. 
\subsection{Approximation Case, Thin-Plate Splines}\RSlabel{SecExaAppTPS}
We use the associated \M kernel at scale 100
to generate a set $X$ of $n=15$ points for $Q=3$
(top left of Figure \RSref{FigAppTPS}). We shall keep this set
for this section. The corresponding modified CPD kernel
$K_X((0,0),(x,y))$ is in the center, while the Power Function $K_X((x,y),(x,y))$ is to the right. It has no zeros because we are
in the Approximation case. Using the modified
CPD kernel $K_X$, a Newton expansion is
calculated, giving the additional black points in the left
of Figure \RSref{FigAppTPS2}
Using the Newton basis,
a random function is constructed (centre), and the 11th Newton basis function is
to the right.  If one runs the expansion algorithm directly on the associated
\M kernel at a large scale, the results are very similar, of course,
but the computation is unstable. The first $Q=3$ Newton basis functions
are close to, but different from polynomials.
\begin{figure}[hbt]
  \begin{center}
\includegraphics[width=3.0cm,height=3.0cm]{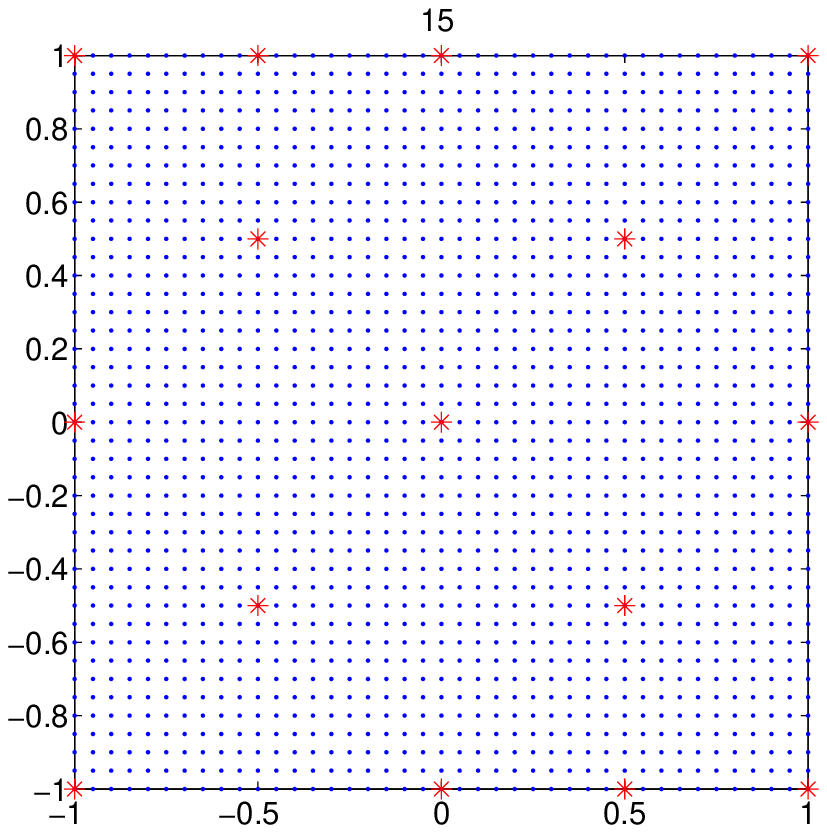} 
\includegraphics[width=3.0cm,height=3.0cm]{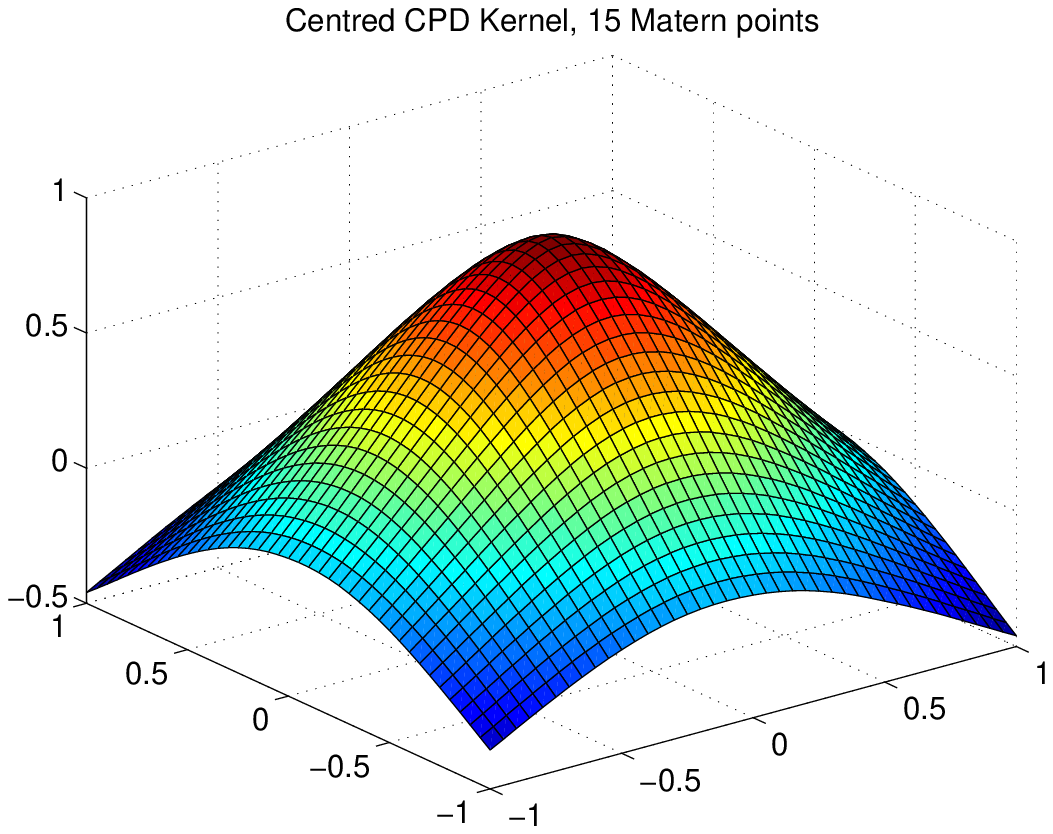} 
\includegraphics[width=3.0cm,height=3.0cm]{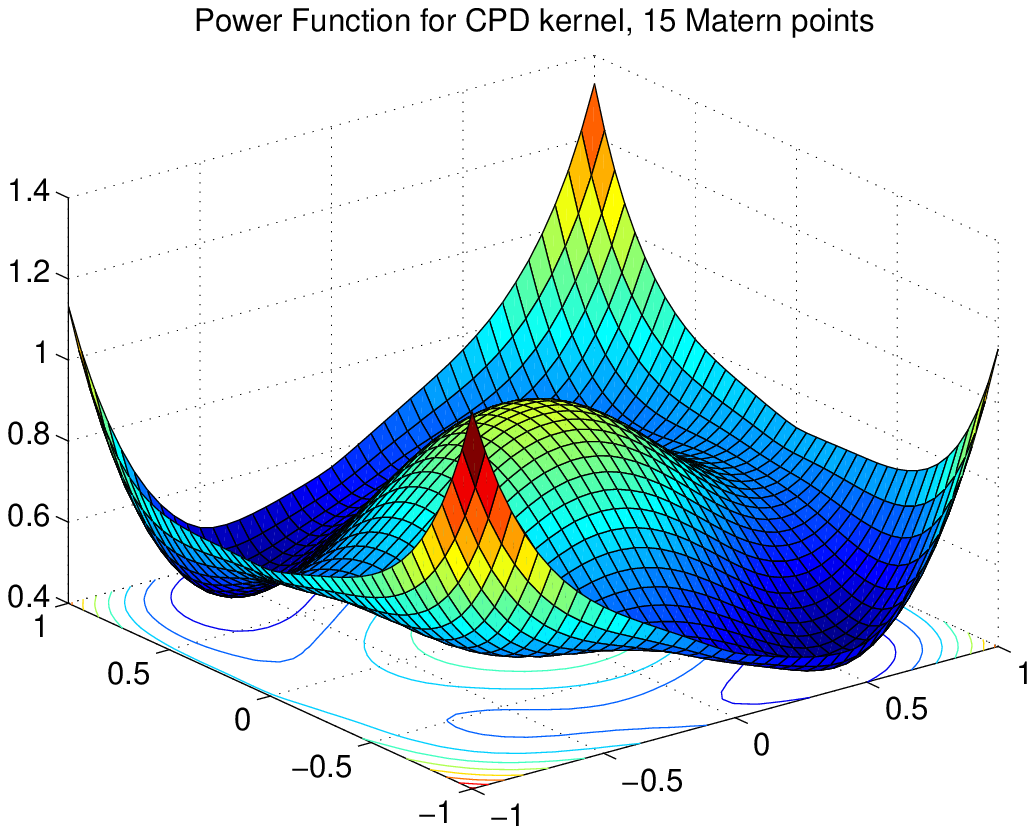} 
\end{center}
\caption{Points of a unisolvent set $X$, the centred kernel, and the Power
  Function based on $X$, for the CPD kernel of thin-plate splines, \M startup
  \RSlabel{FigAppTPS}}
\end{figure}
\begin{figure}[hbt]
  \begin{center}
\includegraphics[width=3.0cm,height=3.0cm]{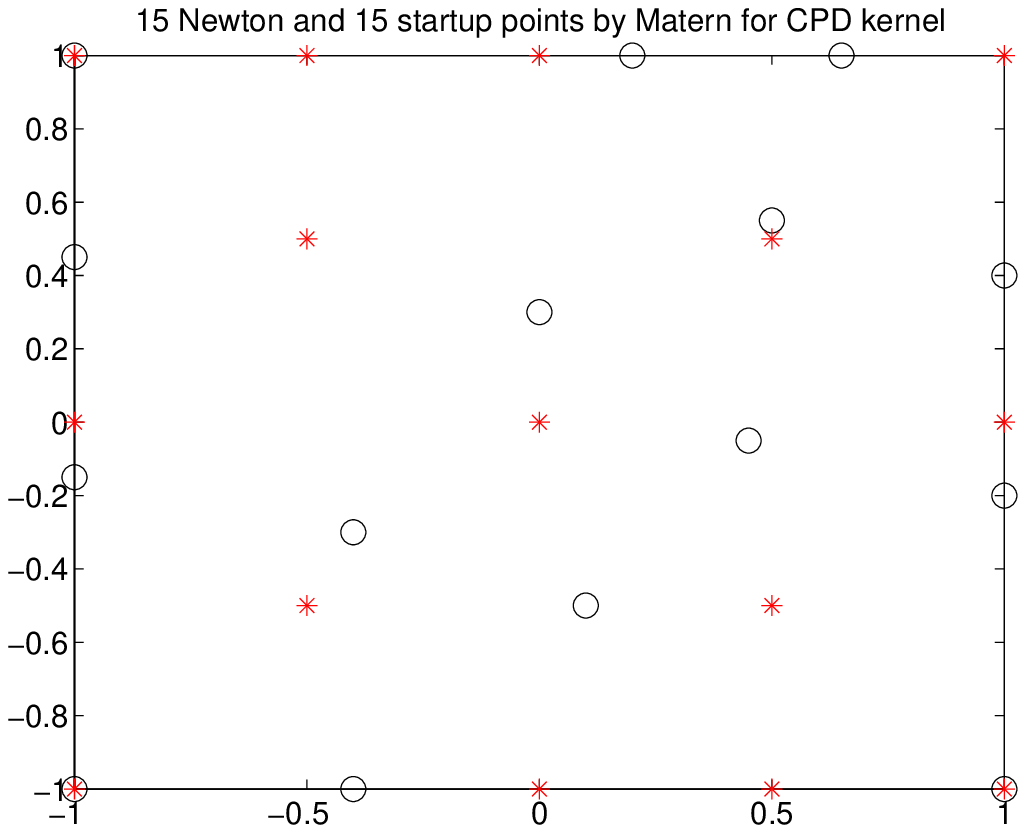} 
\includegraphics[width=3.0cm,height=3.0cm]{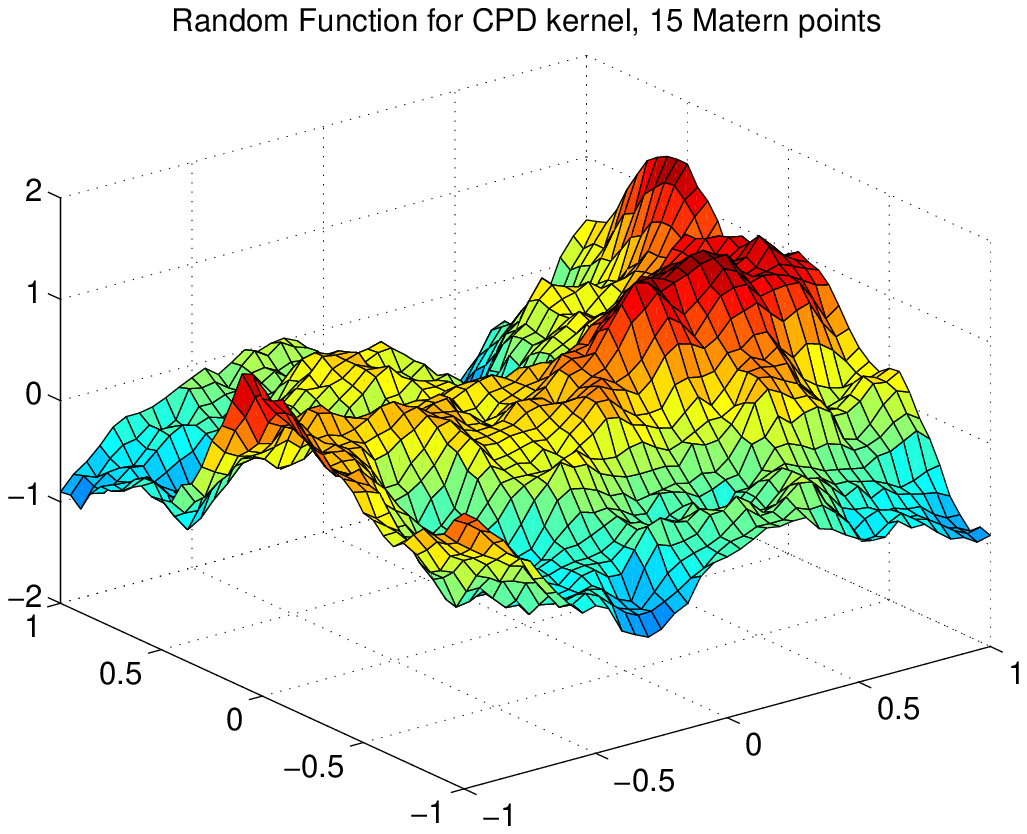} 
\includegraphics[width=3.0cm,height=3.0cm]{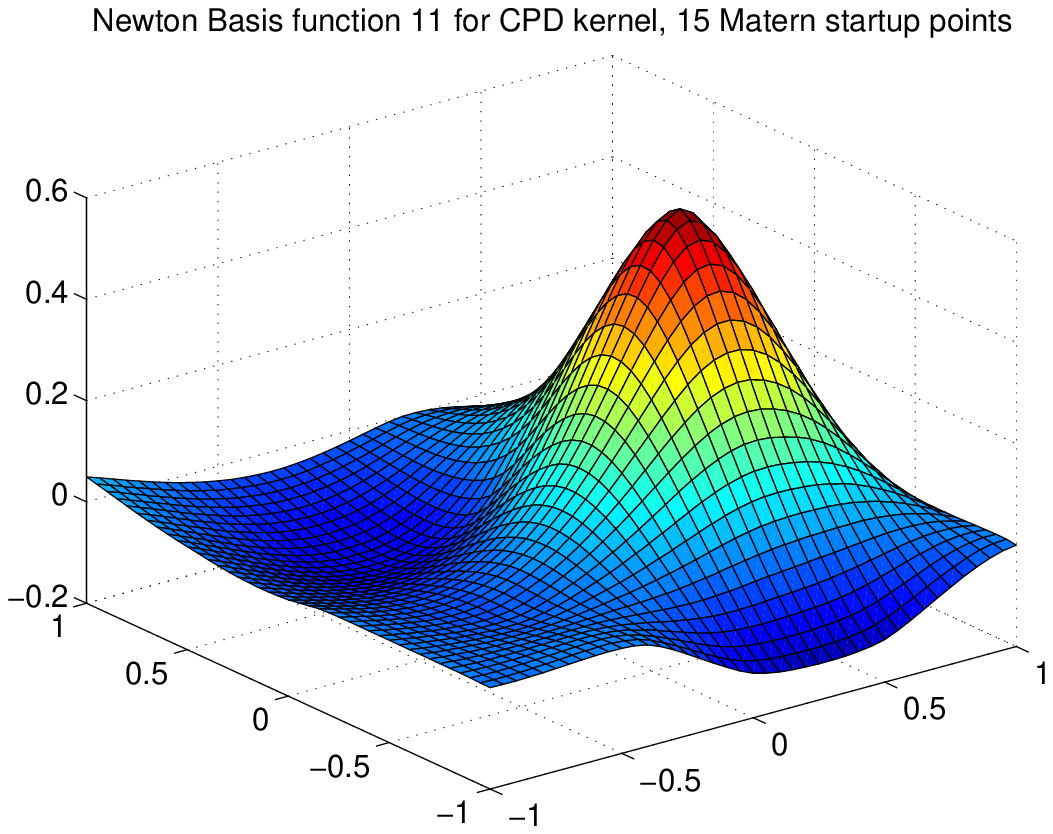} 
\end{center}
\caption{Points of the  Newton expansion, a random function, and a Newton basis
  function for the CPD kernel of thin-plate splines, \M startup
  \RSlabel{FigAppTPS2}}
\end{figure}
\biglf
We now add the polynomial kernel $P_X$  to the CPD kernel $K_X$
and perform a Newton expansion of the extended kernel
from scratch, forgetting the points of $X$.
Figure \RSref{FigExtTPS} shows the first $n=15$ points of the
Newton basis (circles) and the 15 points of the set $X$ (red stars). They are
different. To the right are the centered extended kernel and
the Power Function. Figure\RSref{FigExtTPS2} shows the new 15 Newton basis
points (black circles) compared to the points of $X$ (red stars). They are
coincide with the points chosen for the modified
CPD kernel in Figure \RSref{FigAppTPS2}.
To the right is a random function
and the 11th Newton basis function. Note that only a small part
of the extended kernel of Figure \RSref{FigExtTPS}
comes from the polynomial kernel in Figure \RSref{FigExtTPS2}, compared to the centre plot of
Figure \RSref{FigAppTPS} showing the modified CPD kernel. 
\begin{figure}[hbt]
\begin{center}
\includegraphics[width=3.0cm,height=3.0cm]{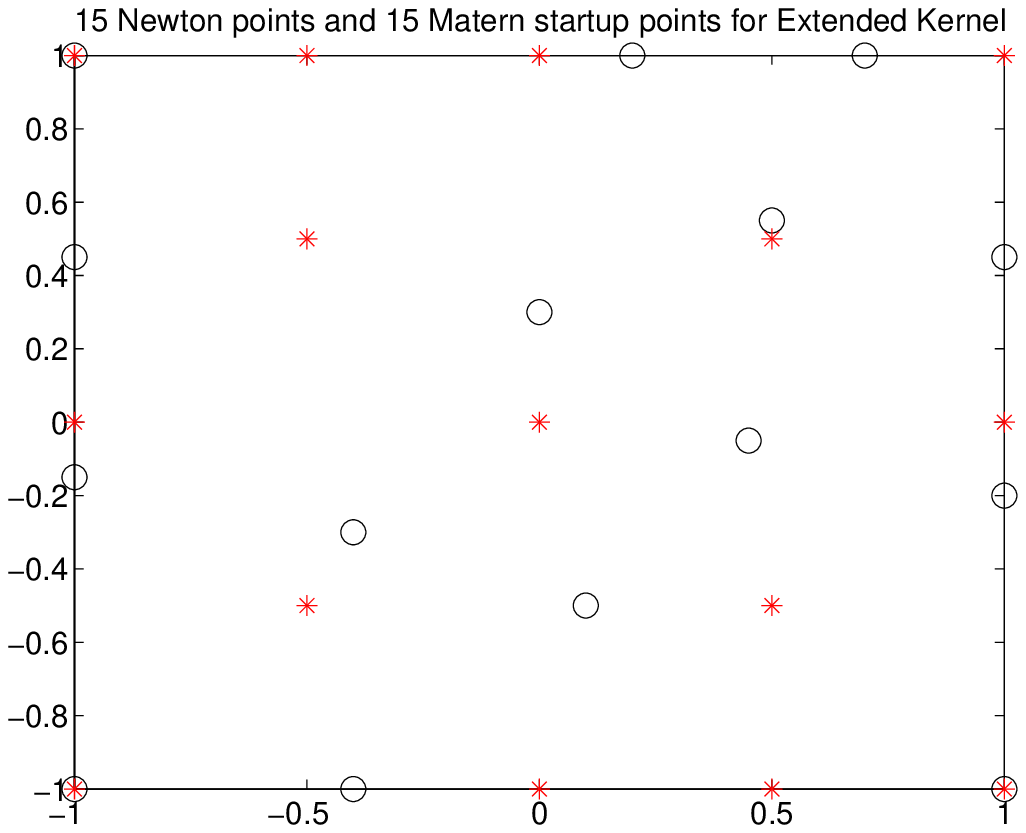} 
\includegraphics[width=3.0cm,height=3.0cm]{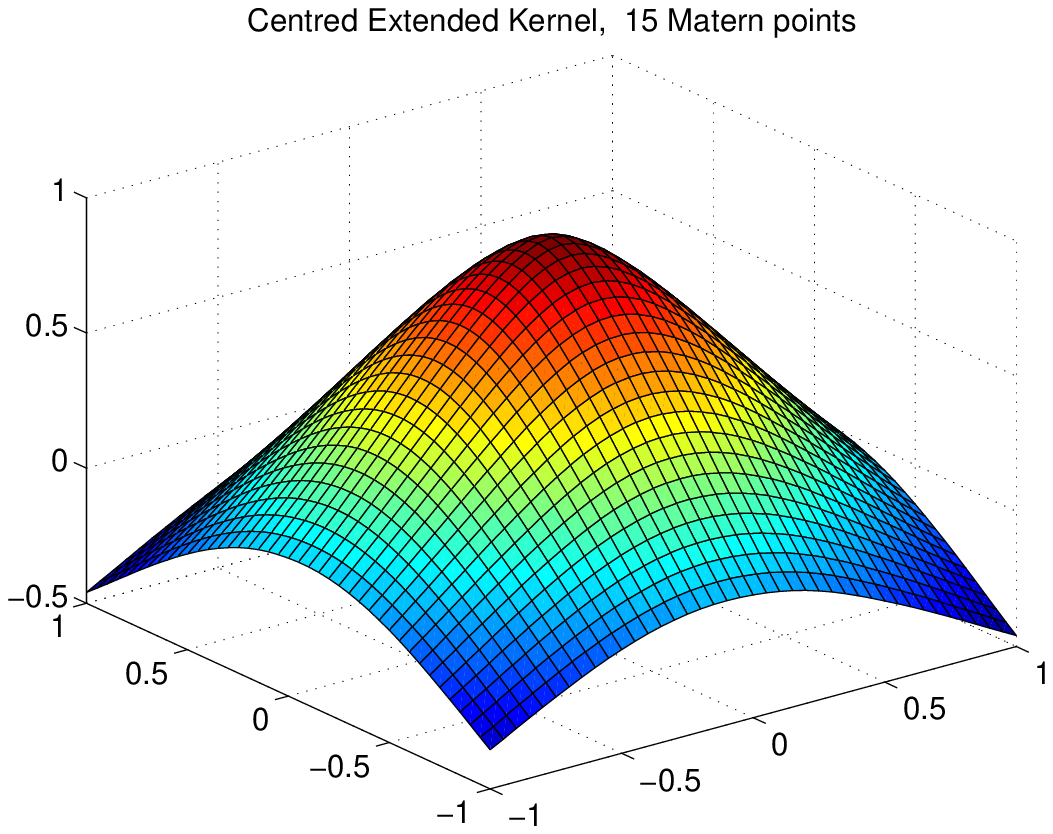} 
\includegraphics[width=3.0cm,height=3.0cm]{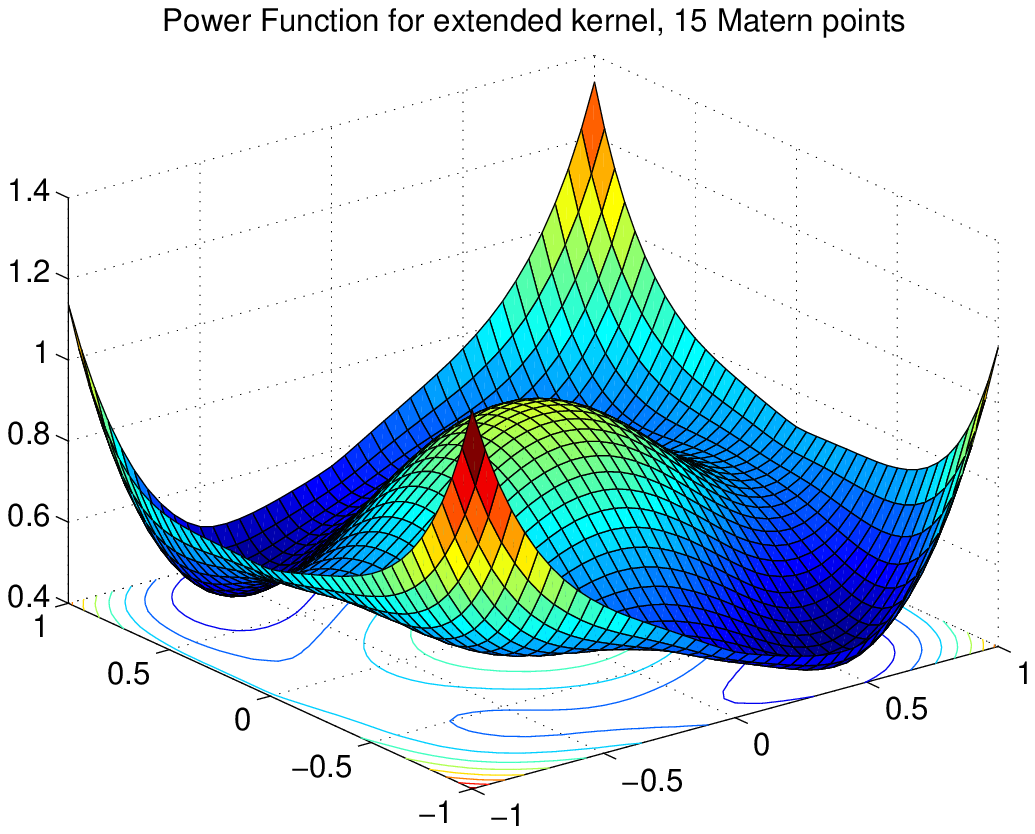} 
\end{center}
\caption{The points of the Newton expansion, the centered 
  kernel, and the Power
  Function for the extended kernel of thin-plate splines, \M startup
  \RSlabel{FigExtTPS}}
\end{figure}
\begin{figure}[hbt]
  \begin{center}
\includegraphics[width=3.0cm,height=3.0cm]{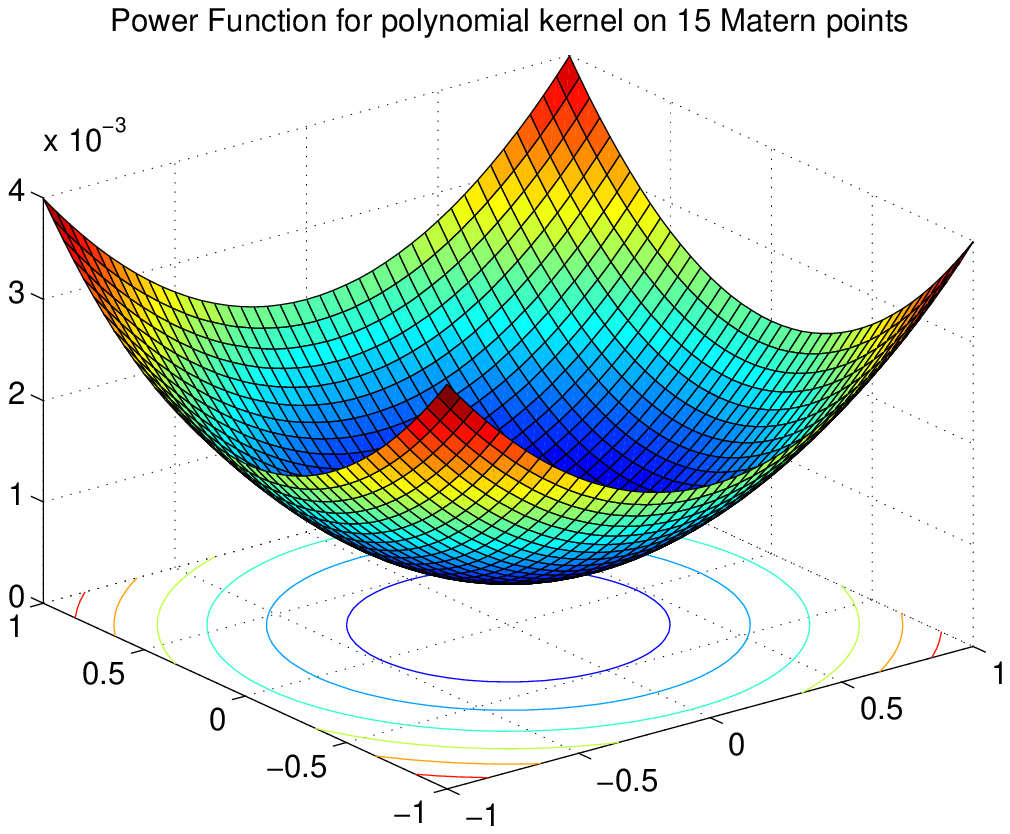} 
\includegraphics[width=3.0cm,height=3.0cm]{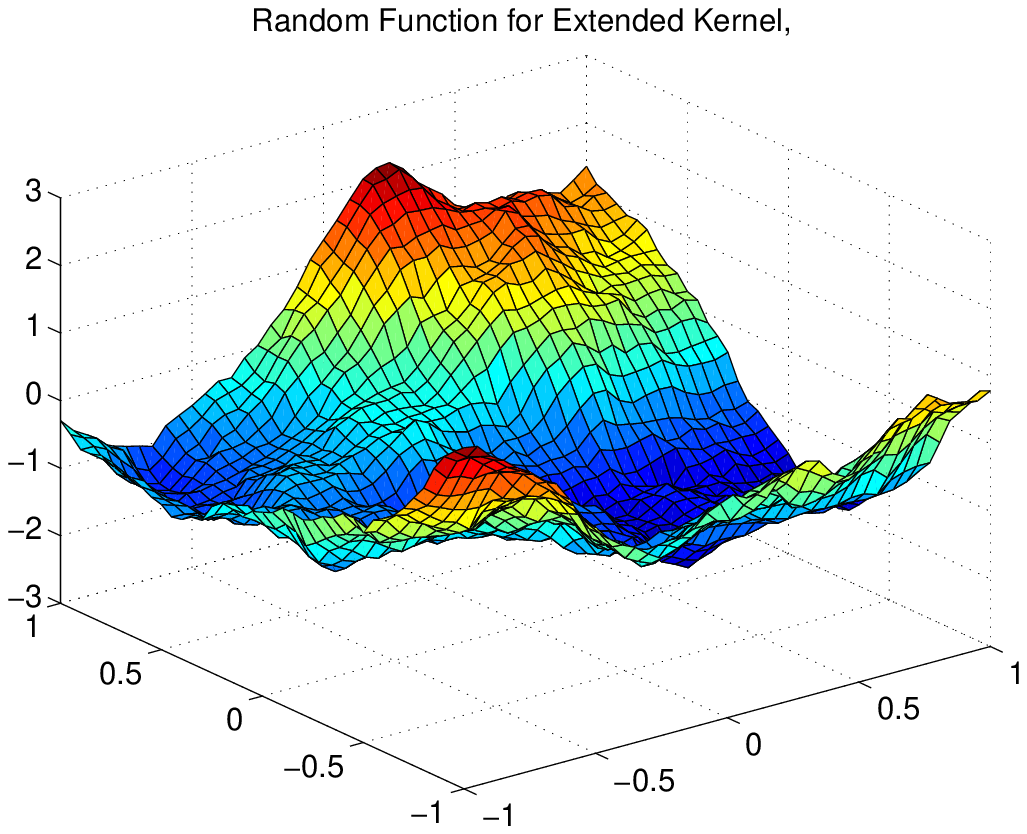} 
\includegraphics[width=3.0cm,height=3.0cm]{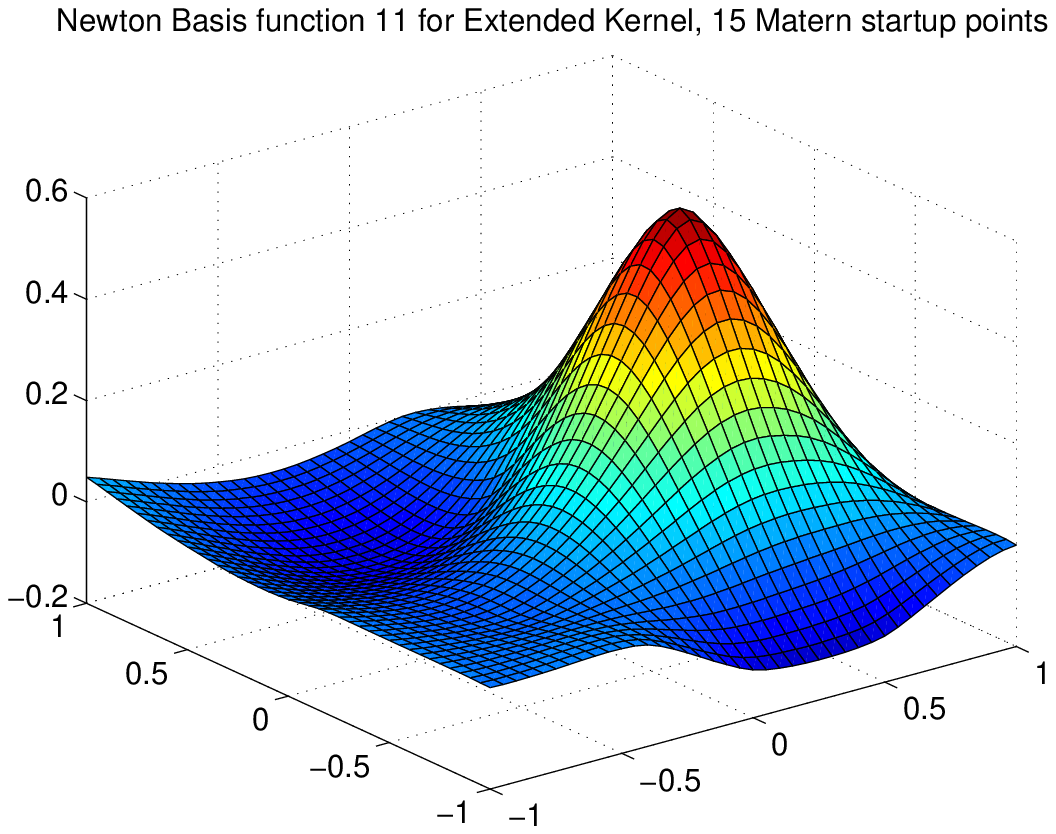} 
\end{center}
\caption{The polynomial Power Function, a random function, and a Newton basis
  function for the extended kernel of thin-plate splines, \M startup
  \RSlabel{FigExtTPS2}}
\end{figure}
\FloatBarrier
\subsection{Approximation Case, Power }\RSlabel{SecExaAppPow}
We now turn to $\phi(r)=r$ in $\R^2$ which is CPD of order 1 with $Q=1$
and constant trend. Again, we use the associated \M kernel at scale 100
to generate a set $X$ of $n=15$ points
(top left of Figure \RSref{FigAppPOW}). All the rest is similar
to the thin-plate spline case above. But the Newton basis point choices in
Figure \RSref{FigAppPOW2} and \RSref{FigExtPOW} now are slightly different.
The polynomial Power Function in Figure \RSref{FigExtPOW2} is now constant.
\begin{figure}[hbt]
  \begin{center}
\includegraphics[width=3.0cm,height=3.0cm]{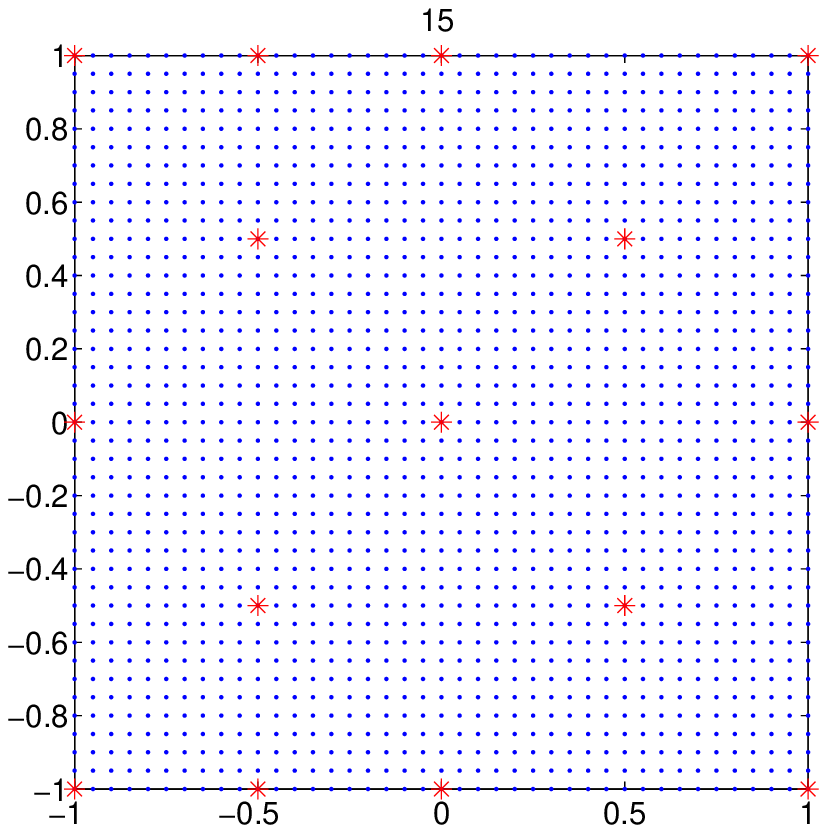} 
\includegraphics[width=3.0cm,height=3.0cm]{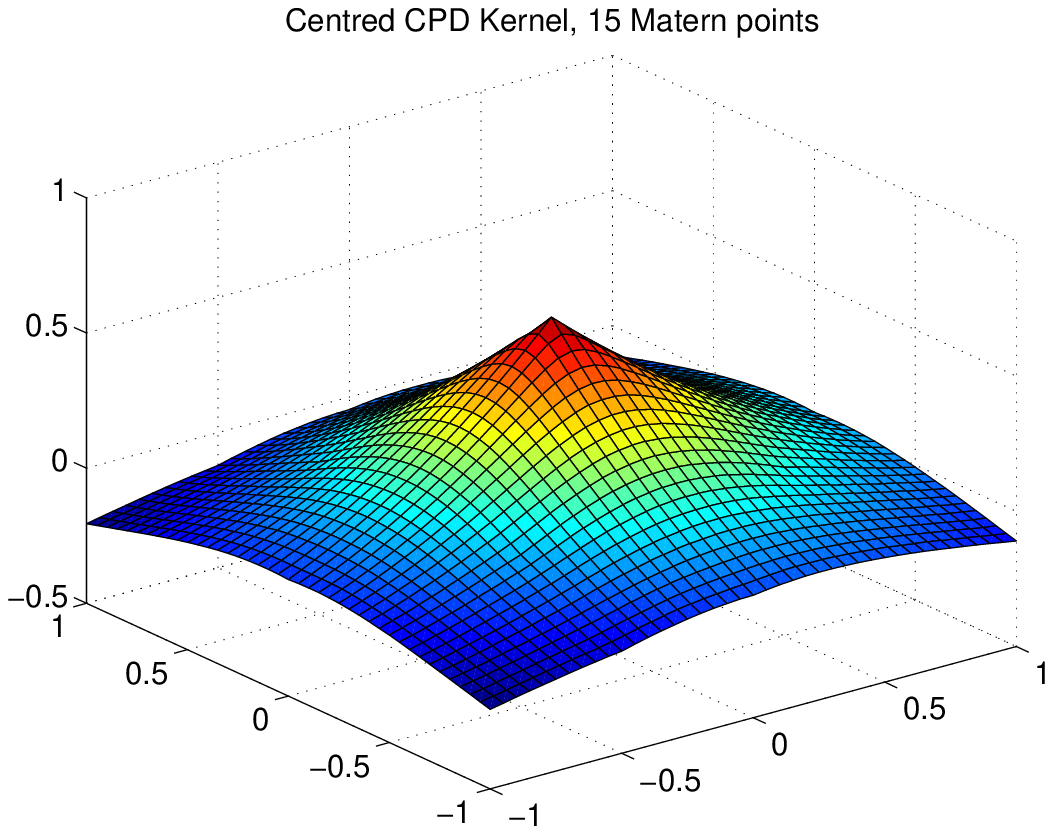} 
\includegraphics[width=3.0cm,height=3.0cm]{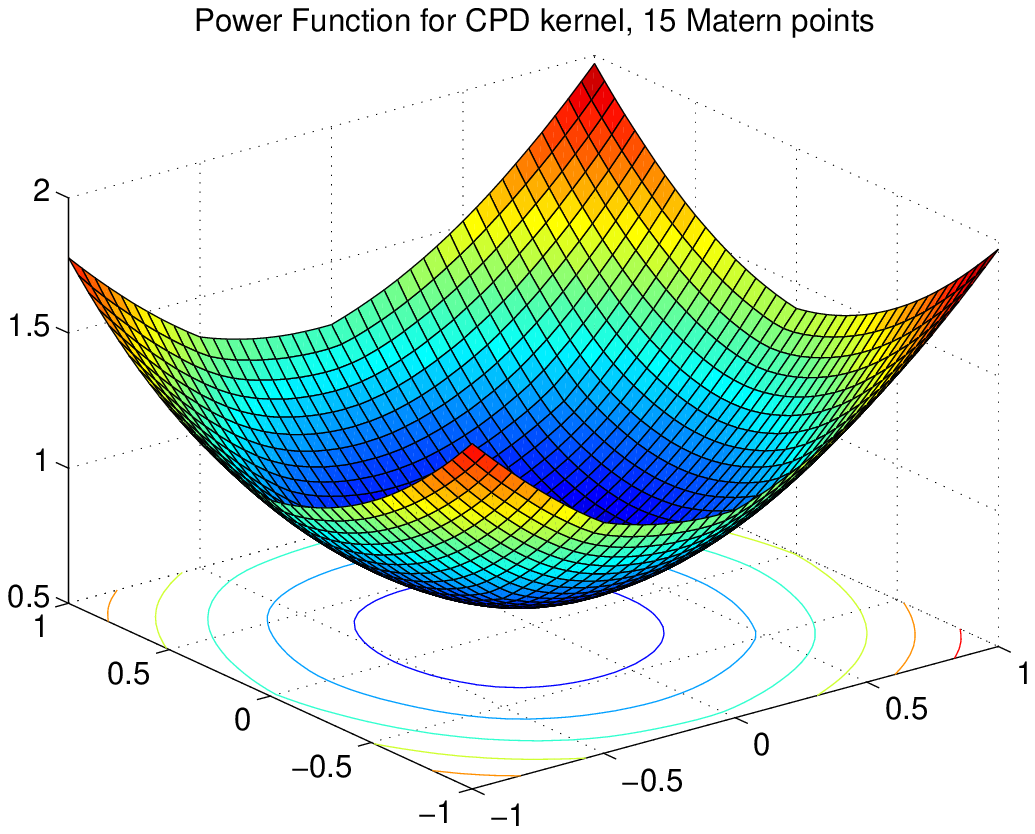}
\end{center}
  \caption{Points of a unisolvent set $X$, the centred modified
    kernel, and the Power
  Function based on $X$, for the modified CPD kernel of the power, \M startup
  \RSlabel{FigAppPOW}}
\end{figure}
\begin{figure}[hbt]
\begin{center}
\includegraphics[width=3.0cm,height=3.0cm]{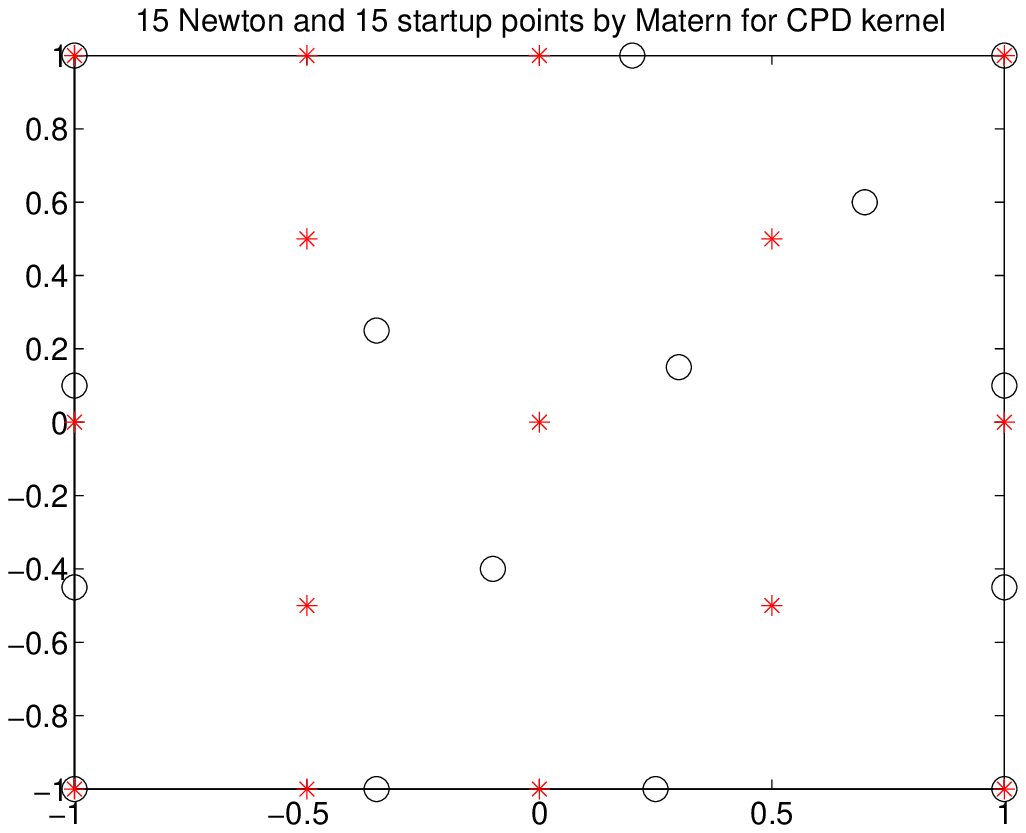} 
\includegraphics[width=3.0cm,height=3.0cm]{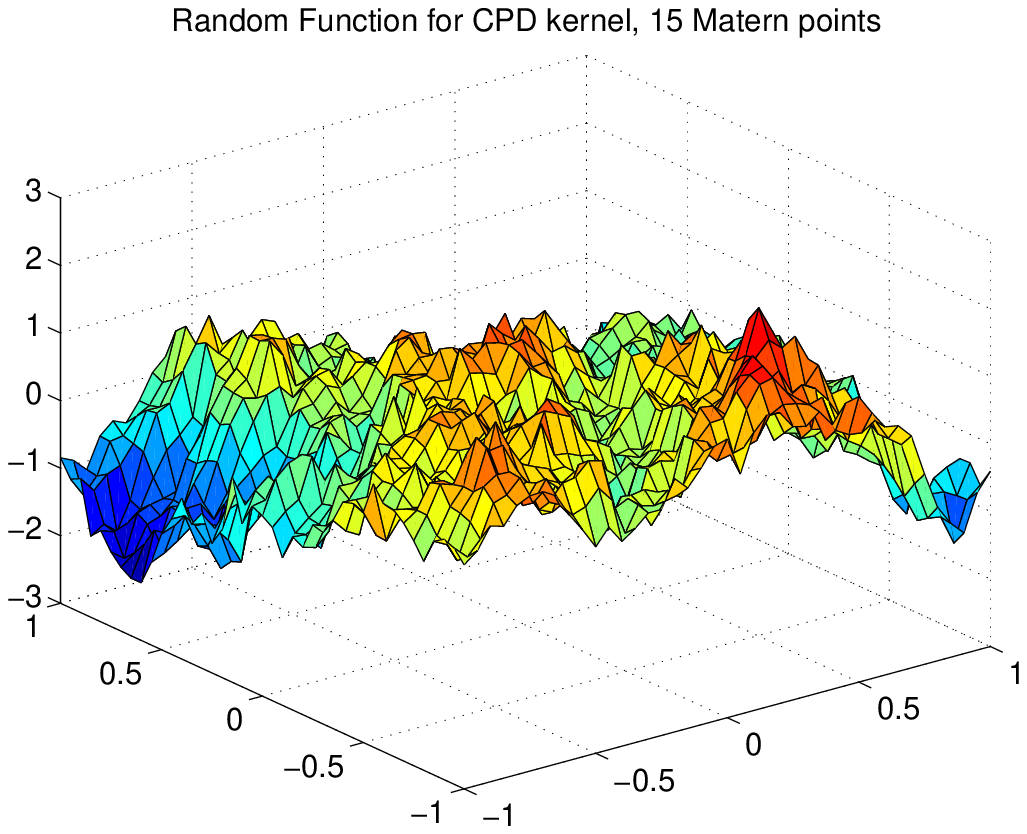} 
\includegraphics[width=3.0cm,height=3.0cm]{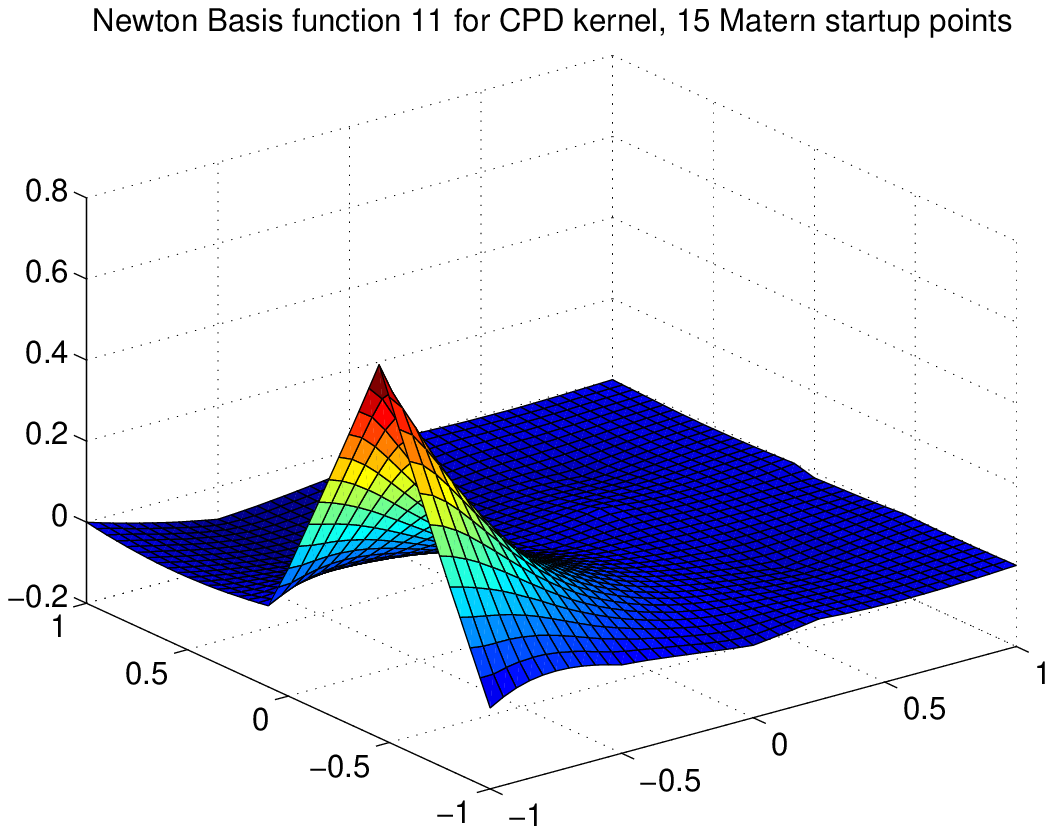}
\end{center}
\caption{Points of a Newton expansion, a random function, and a Newton basis
  function for the modified CPD kernel of the power, \M startup
  \RSlabel{FigAppPOW2}}
\end{figure}
\begin{figure}[hbt]
\begin{center}
\includegraphics[width=3.0cm,height=3.0cm]{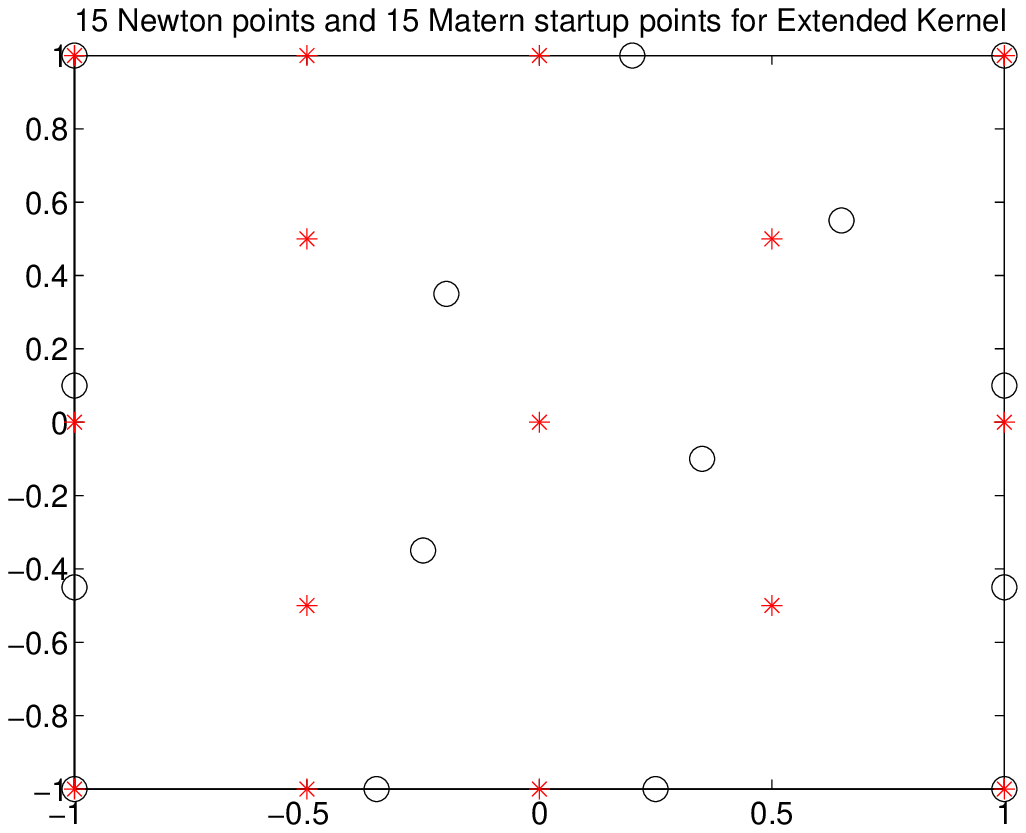} 
\includegraphics[width=3.0cm,height=3.0cm]{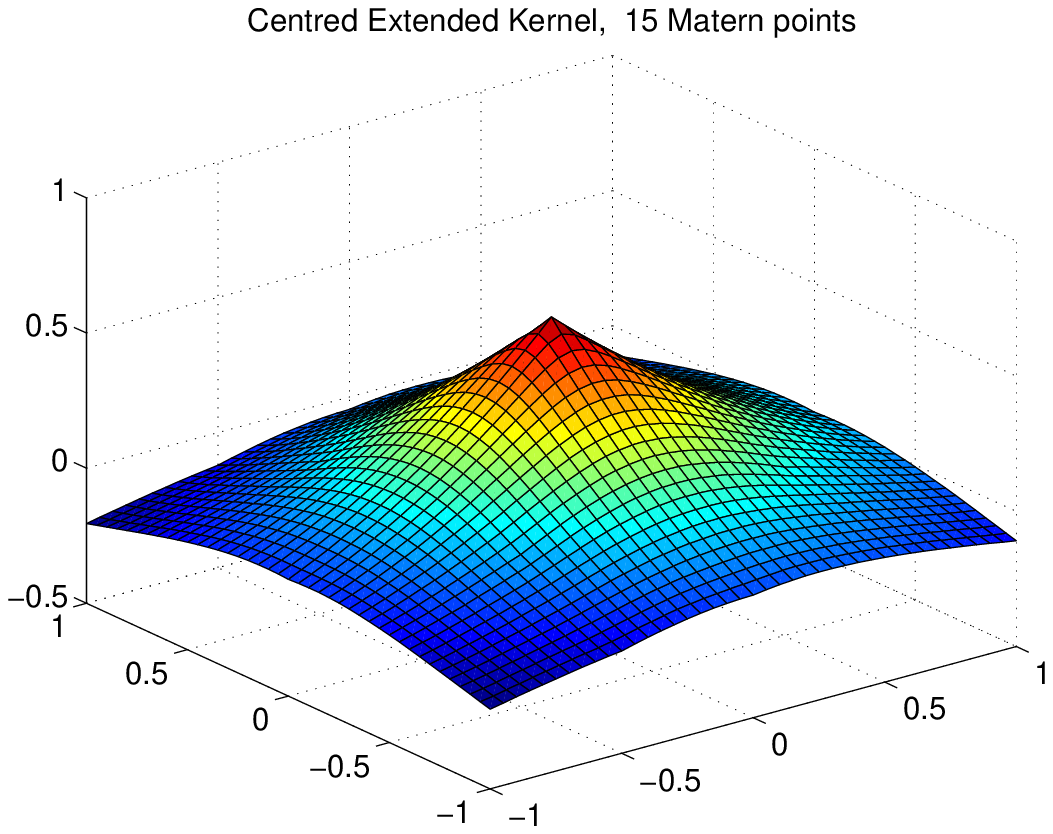} 
\includegraphics[width=3.0cm,height=3.0cm]{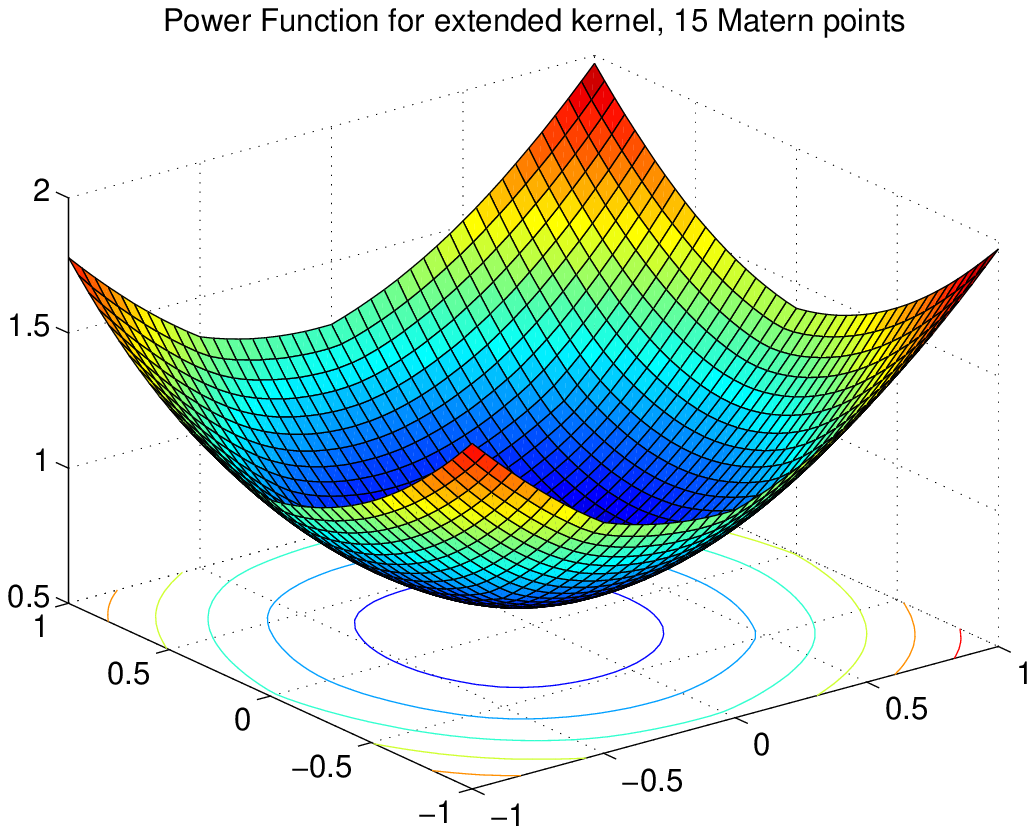} 
\end{center}
\caption{Points of a Newton expansion, the centered kernel, and the Power
  Function for the extended kernel of the power, \M startup
  \RSlabel{FigExtPOW}}
\end{figure}
\begin{figure}[hbt]
  \begin{center}
\includegraphics[width=3.0cm,height=3.0cm]{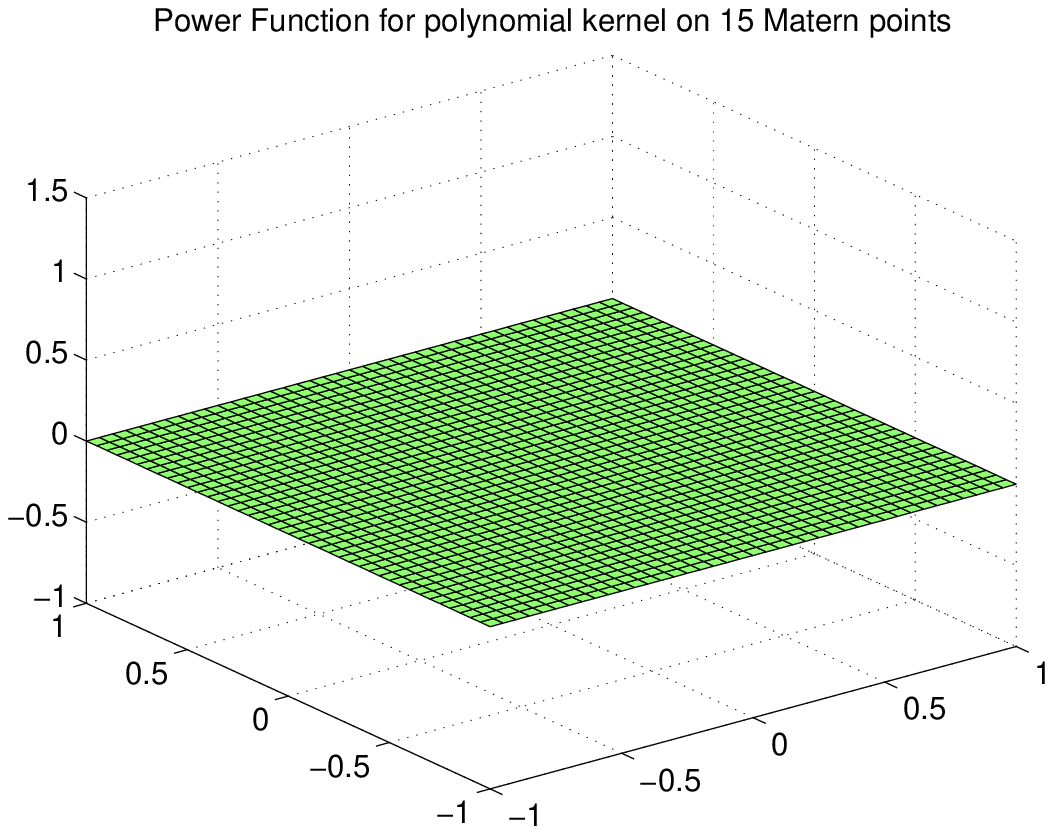} 
\includegraphics[width=3.0cm,height=3.0cm]{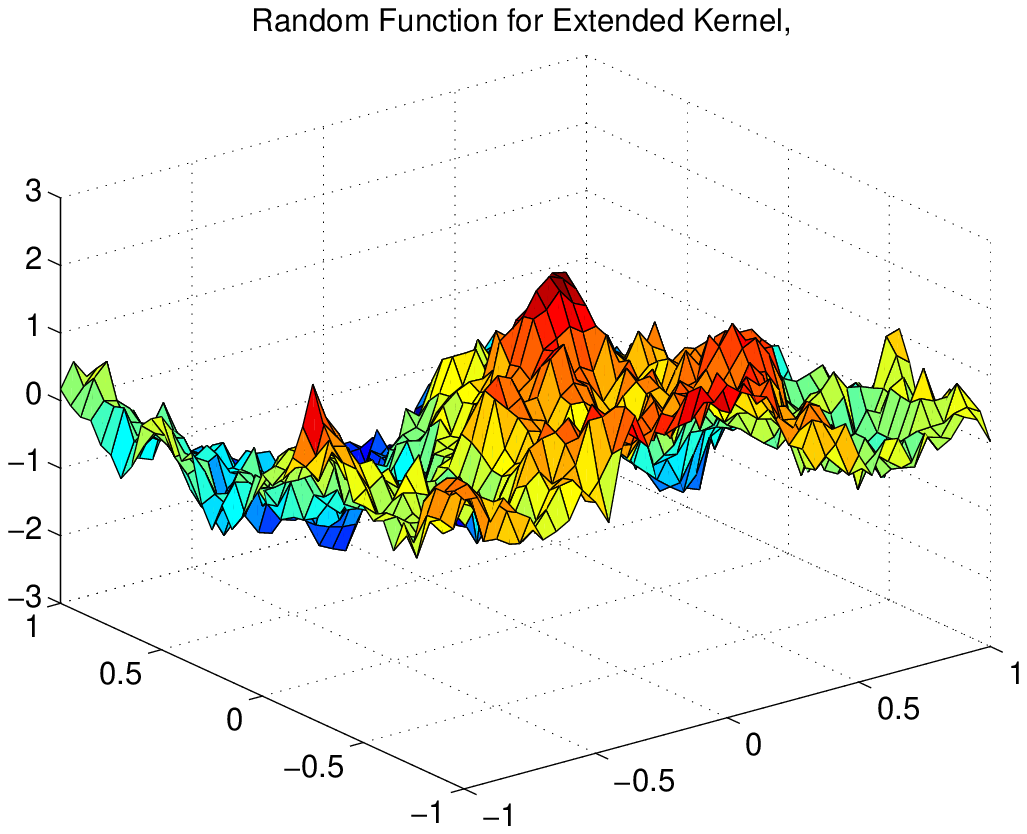} 
\includegraphics[width=3.0cm,height=3.0cm]{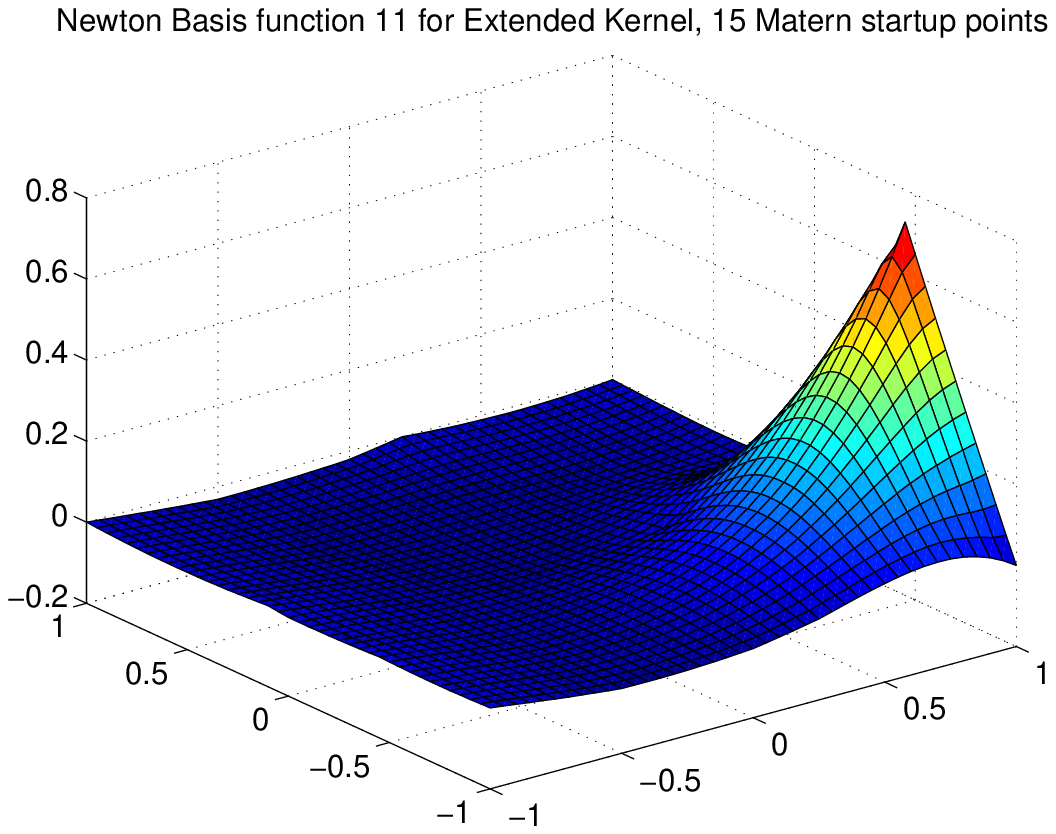} 
\end{center}
\caption{The polynomial Power Function, a random function, and a Newton basis
  function for the extended kernel of the power, \M startup
  \RSlabel{FigExtPOW2}}
\end{figure}
\FloatBarrier
\subsection{Interpolation Case, Thin-Plate Splines, \M startup}\RSlabel{SecExaIntTPSMatern}
We use the associated \M kernel at scale 100
to generate a set $X$ of only $Q=3$ points
(top left of Figure \RSref{FigIntMaternTPS}).
The rest is like Section \RSref{SecExaAppTPS}. But the Newton basis point choices in
Figure \RSref{FigIntMaternTPS2} and \RSref{FigIntExtMaternTPS} now are slightly different.
\begin{figure}[hbt]
  \begin{center}
\includegraphics[width=3.0cm,height=3.0cm]{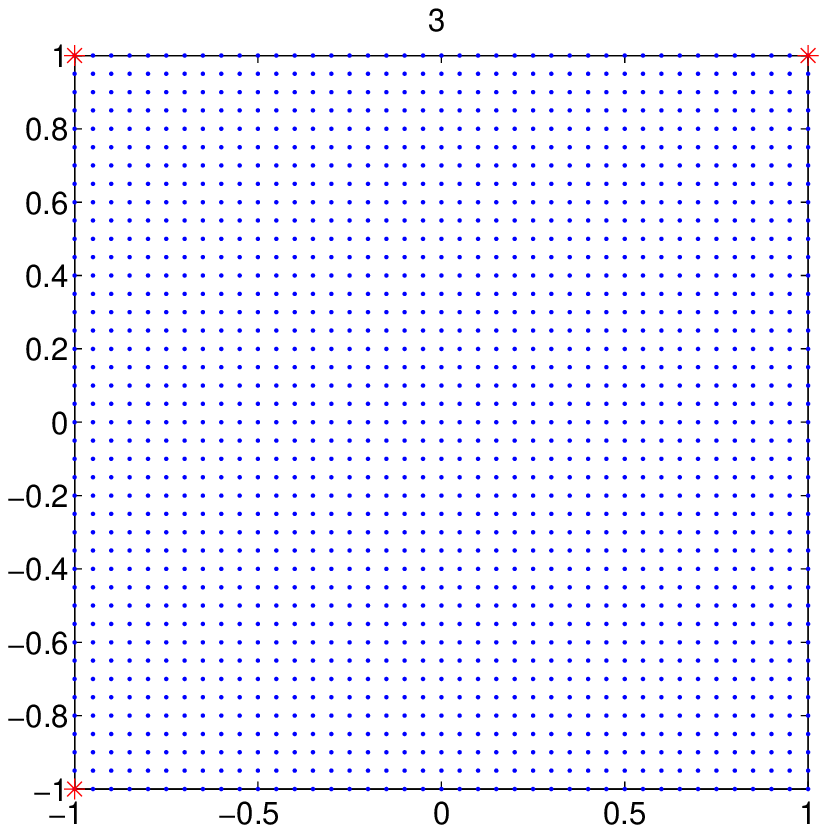} 
\includegraphics[width=3.0cm,height=3.0cm]{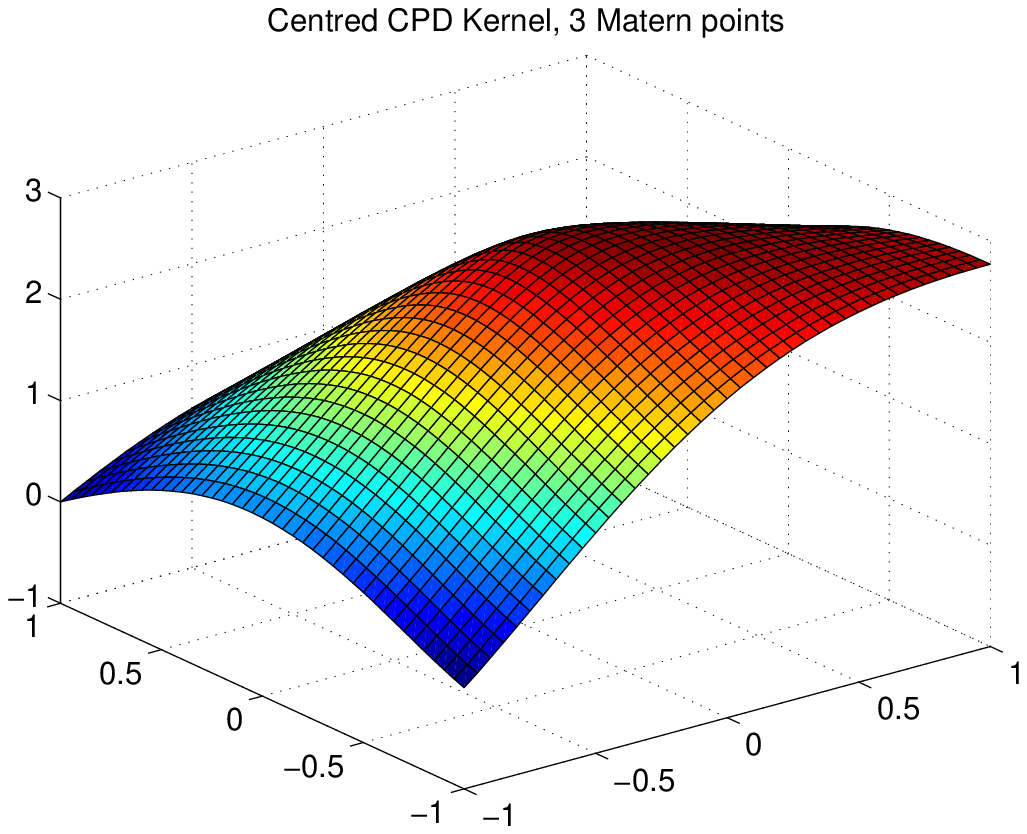} 
\includegraphics[width=3.0cm,height=3.0cm]{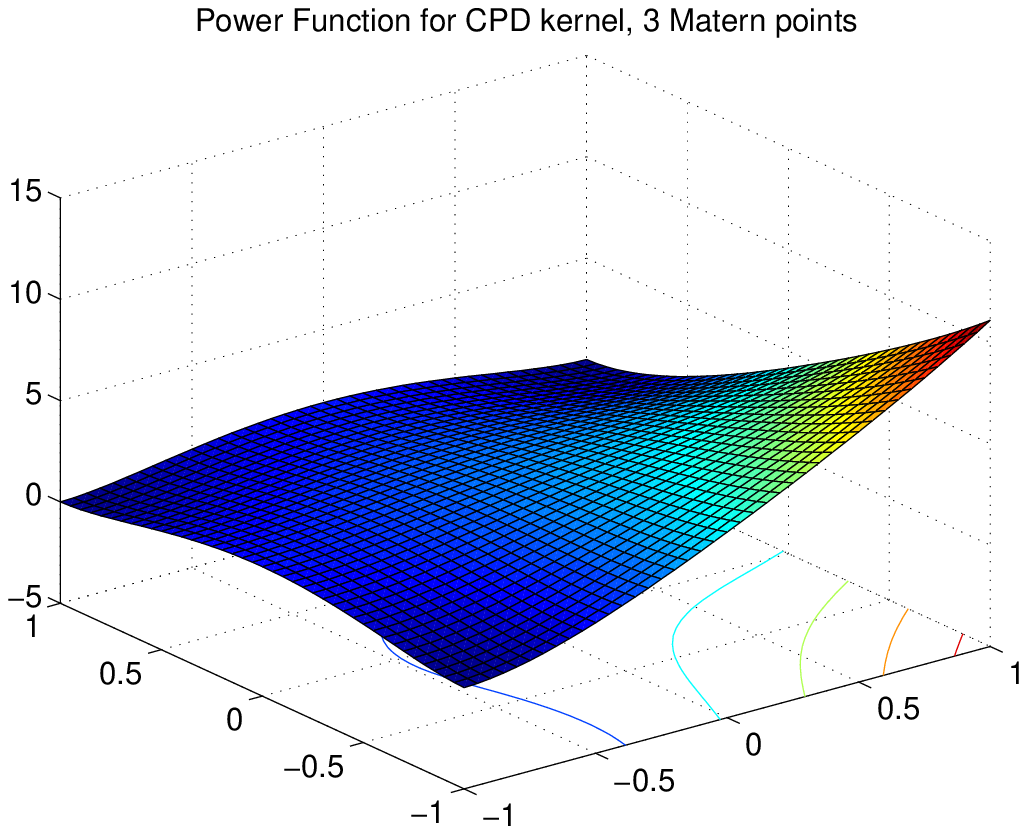} 
\end{center}
  \caption{Points of a unisolvent set $X$, the centred modified
    kernel, and the Power
  Function based on $X$, for the modified CPD kernel of thin-plate splines, \M startup
  \RSlabel{FigIntMaternTPS}}
\end{figure}
\begin{figure}[hbt]
  \begin{center}
\includegraphics[width=3.0cm,height=3.0cm]{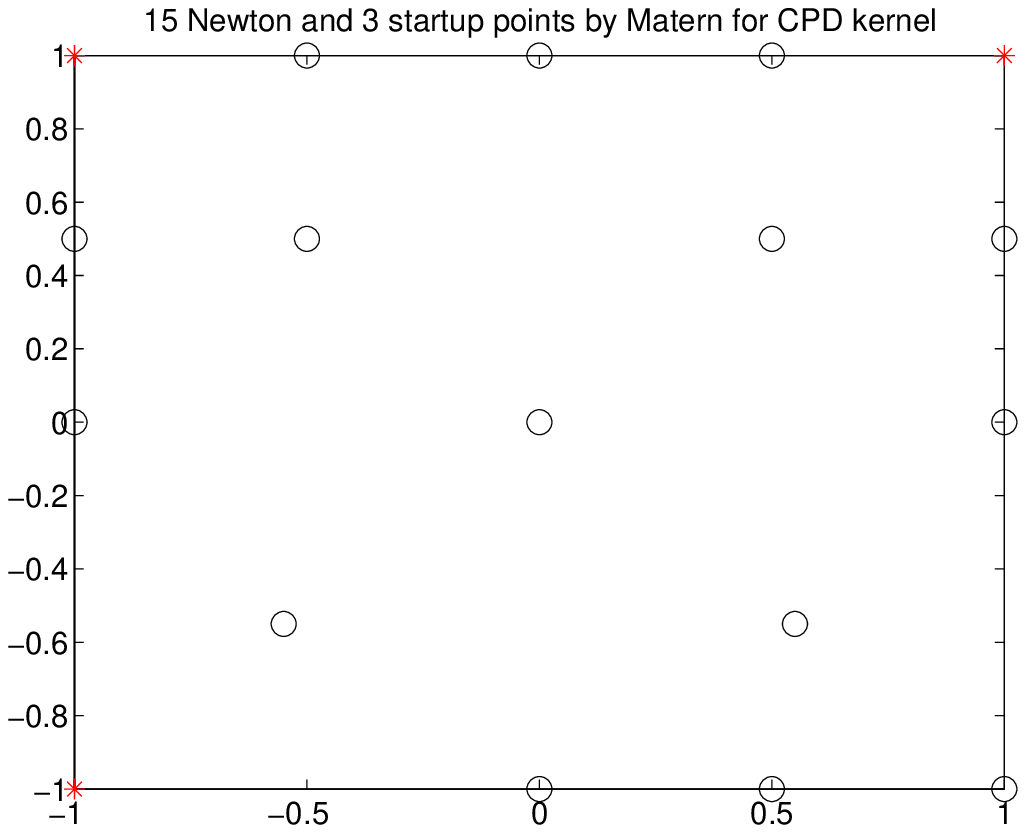} 
\includegraphics[width=3.0cm,height=3.0cm]{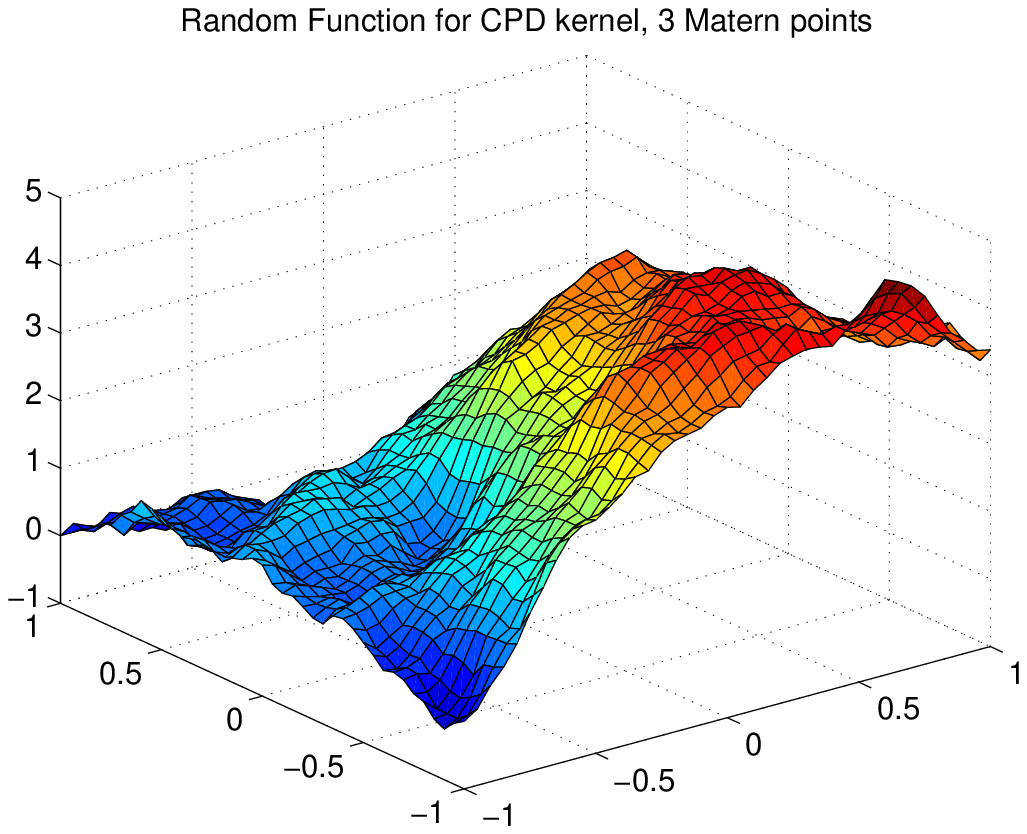} 
\includegraphics[width=3.0cm,height=3.0cm]{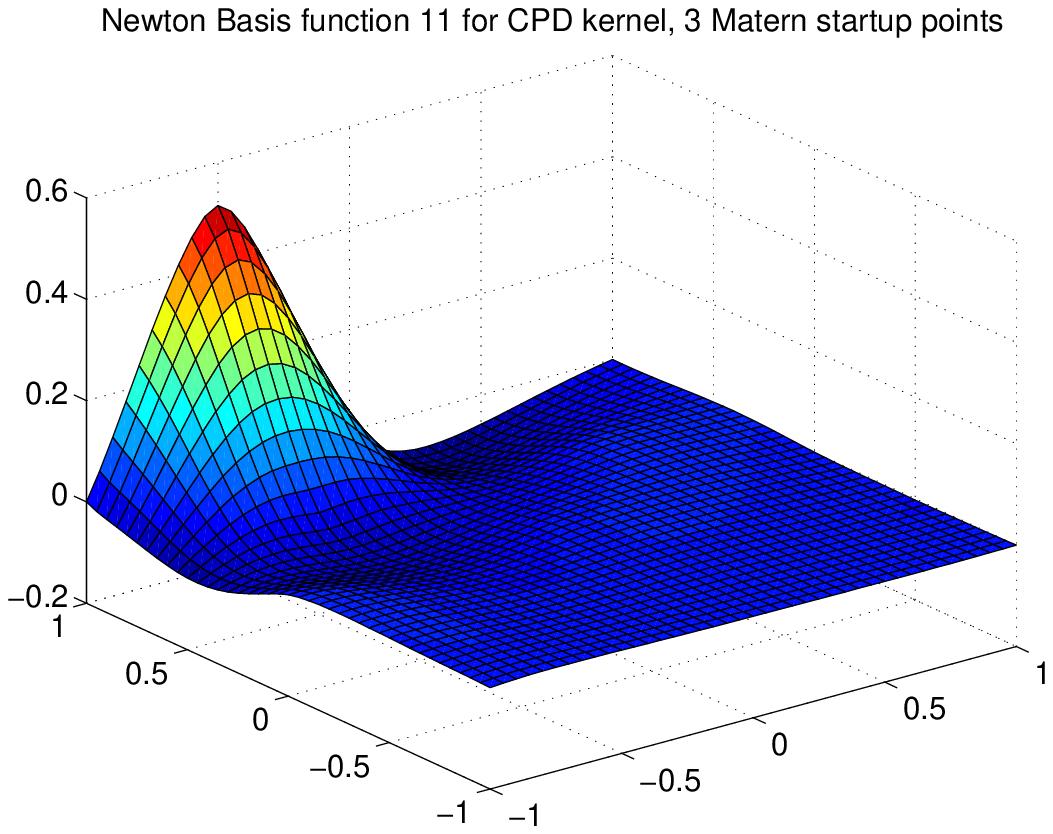} 
\end{center}
\caption{Points of a Newton expansion, a random function, and a Newton basis
  function for the modified CPD kernel of thin-plate splines, \M startup
  \RSlabel{FigIntMaternTPS2}}
\end{figure}
\biglf
\begin{figure}[hbt]
\begin{center}
\includegraphics[width=3.0cm,height=3.0cm]{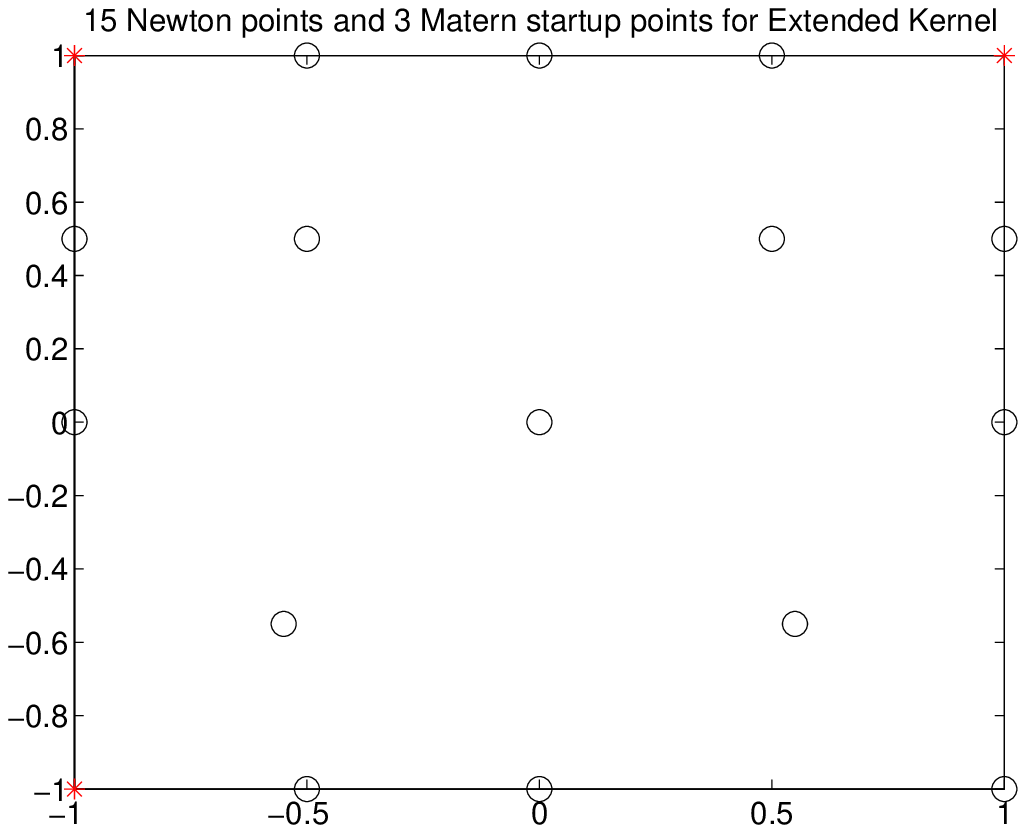} 
\includegraphics[width=3.0cm,height=3.0cm]{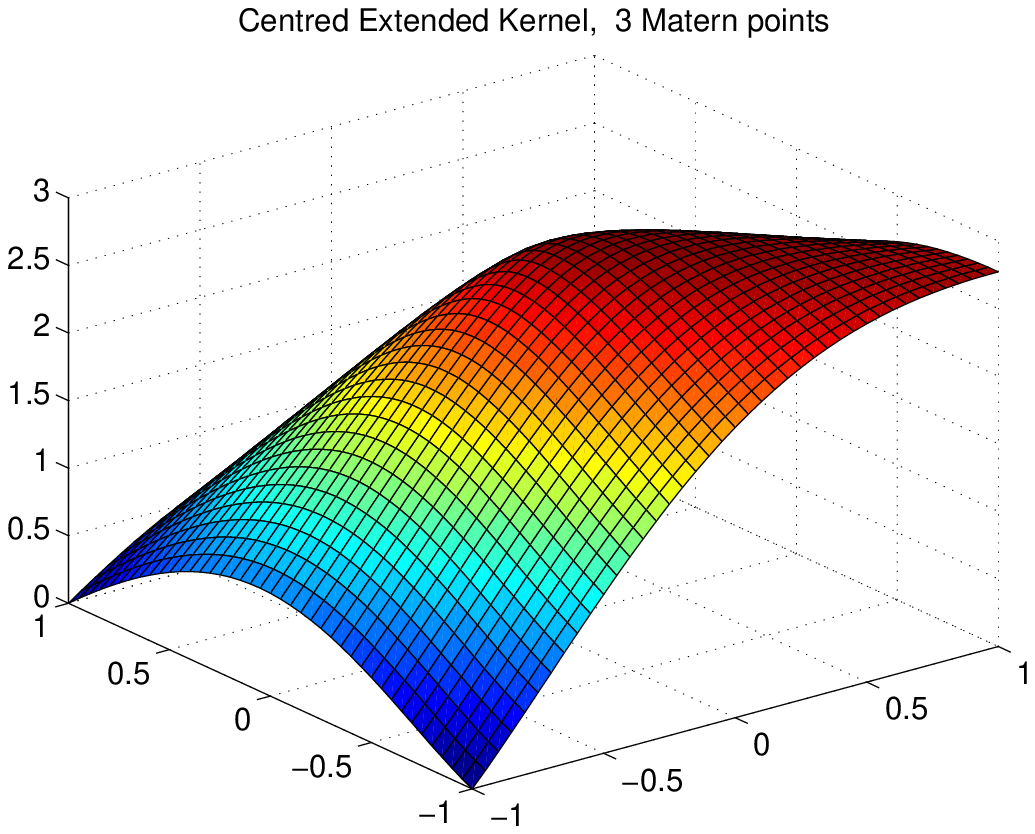} 
\includegraphics[width=3.0cm,height=3.0cm]{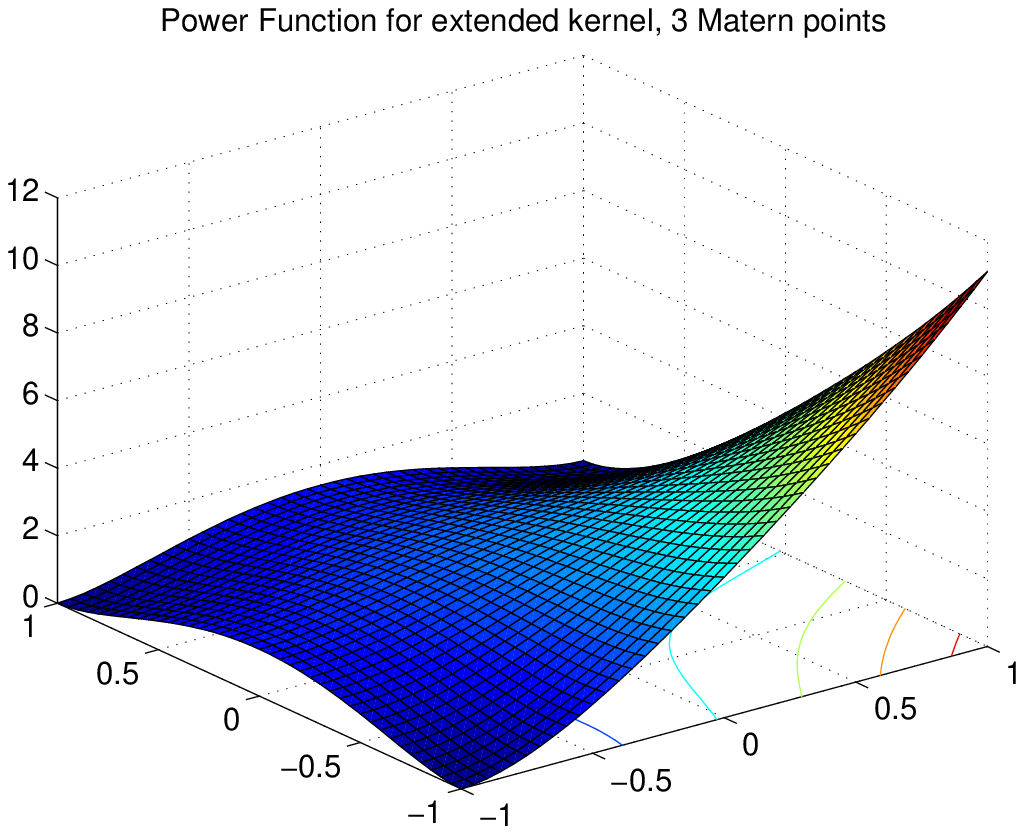} 
\end{center}
\caption{Points of a Newton expansion, the centered kernel, and the Power
  Function for the extended kernel of thin-plate splines, \M startup
  \RSlabel{FigIntExtMaternTPS}}
\end{figure}
\begin{figure}[hbt]
  \begin{center}
\includegraphics[width=3.0cm,height=3.0cm]{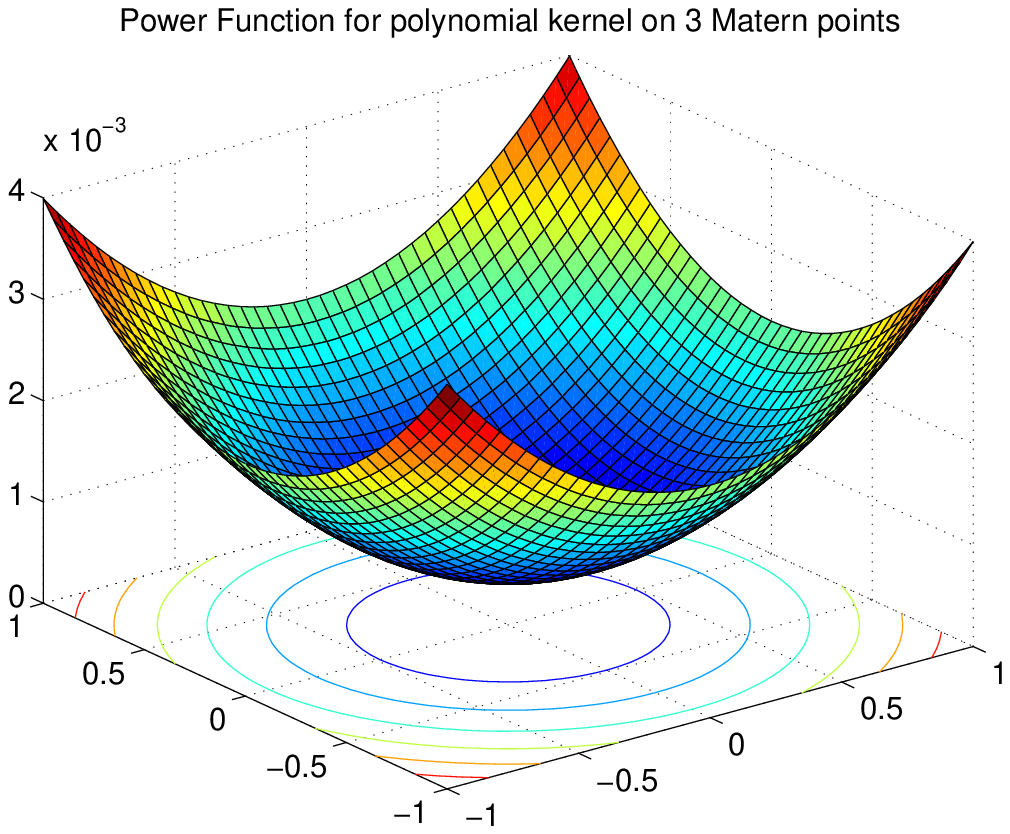} 
\includegraphics[width=3.0cm,height=3.0cm]{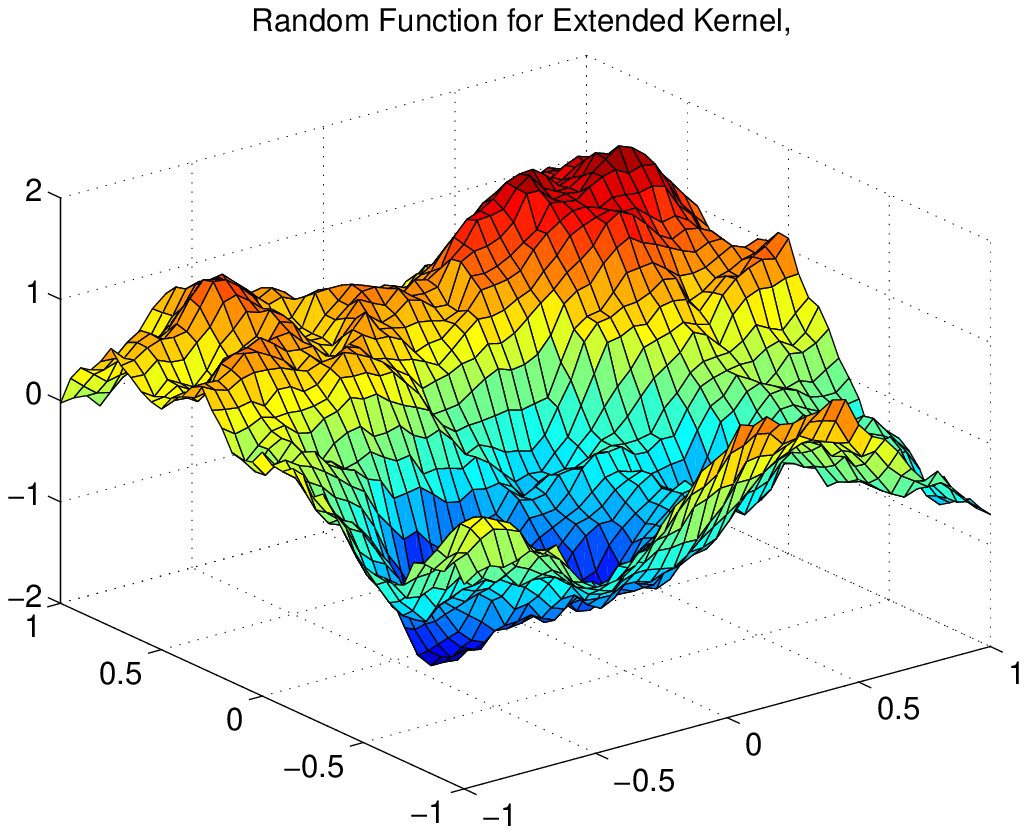} 
\includegraphics[width=3.0cm,height=3.0cm]{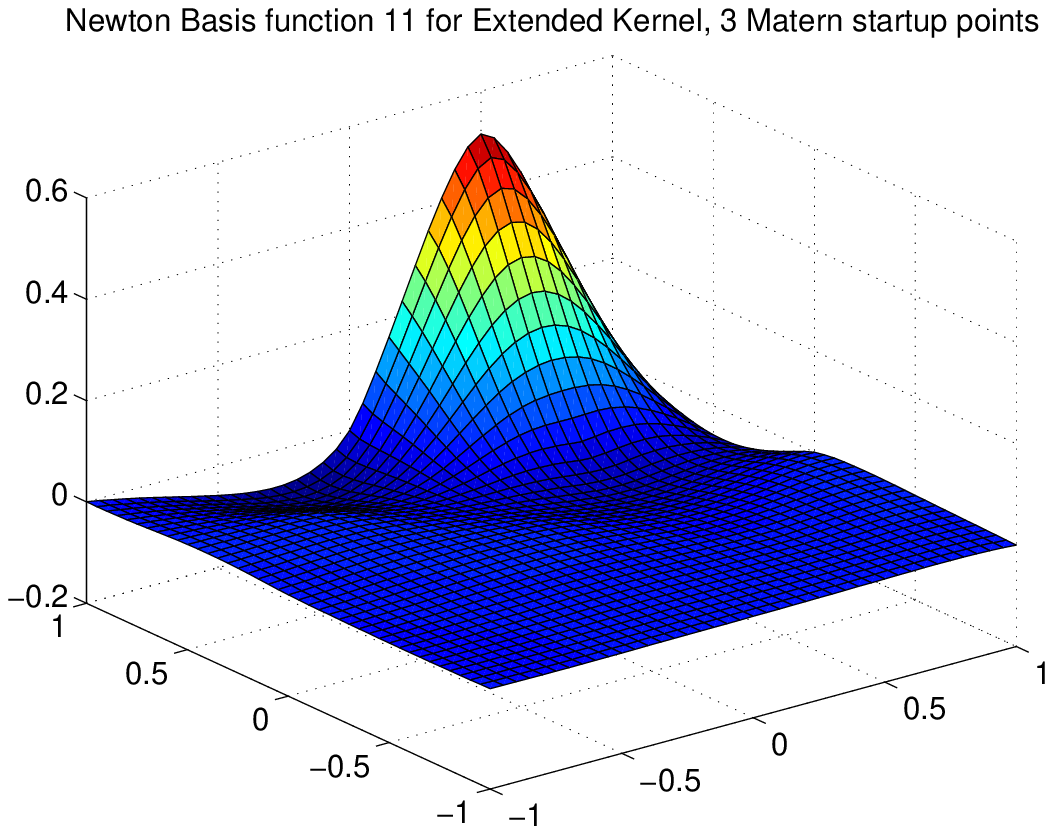} 
\end{center}
\caption{The polynomial Power Function, a random function, and a Newton basis
  function for the extended kernel of thin-plate splines, \M startup
  \RSlabel{FigIntExtMaternTPS2}}
\end{figure}
\FloatBarrier
\subsection{Interpolation Case, Thin-Plate Splines, $L_2(X)$ startup}\RSlabel{SecExaIntTPSQR}
We use the $L_2(X)$ method 
to generate a set $X$ of $n=Q$ points
(top left of Figure \RSref{FigIntL2TPS}). The choice is different from the
\M startup, but the rest is not much different from the \M case.
\begin{figure}[hbt]
  \begin{center}
\includegraphics[width=3.0cm,height=3.0cm]{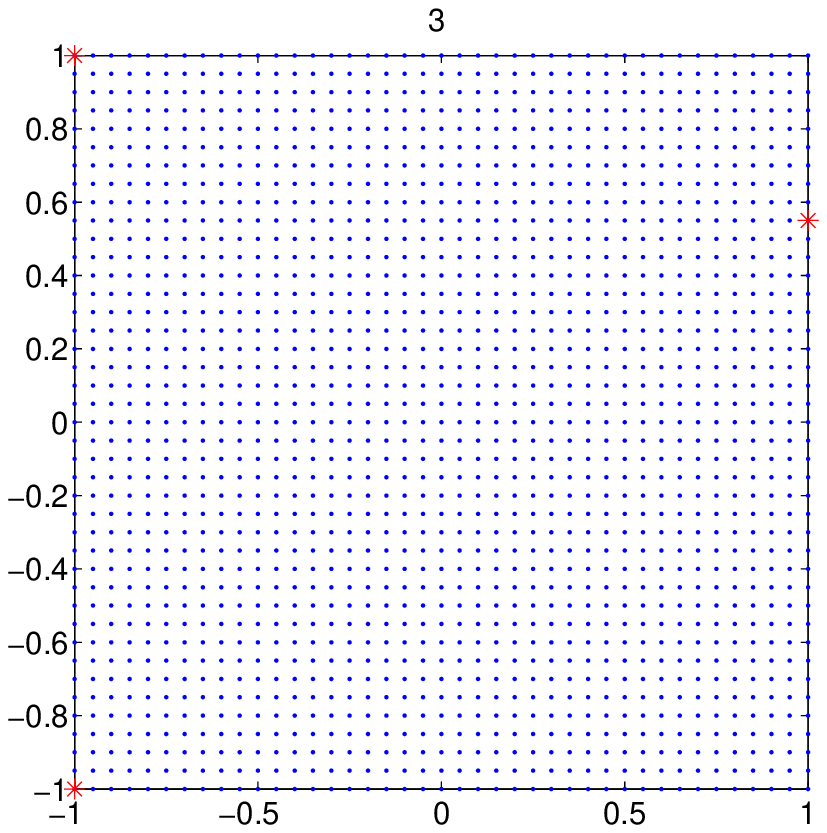} 
\includegraphics[width=3.0cm,height=3.0cm]{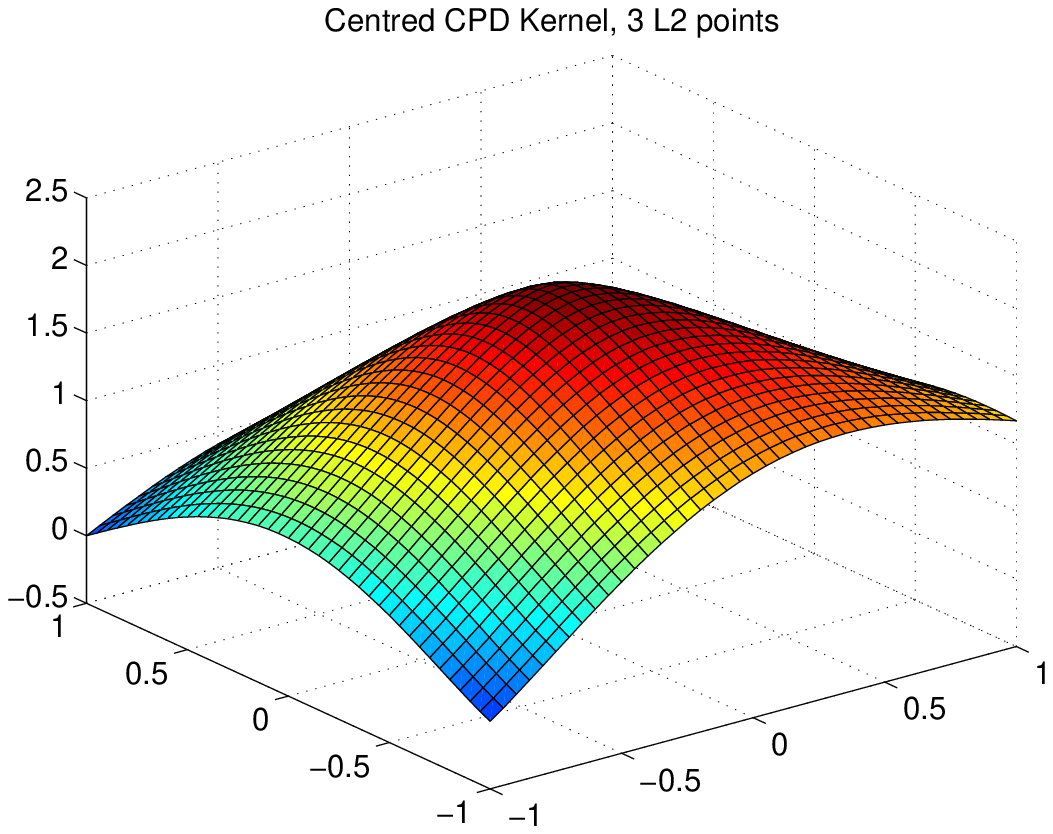} 
\includegraphics[width=3.0cm,height=3.0cm]{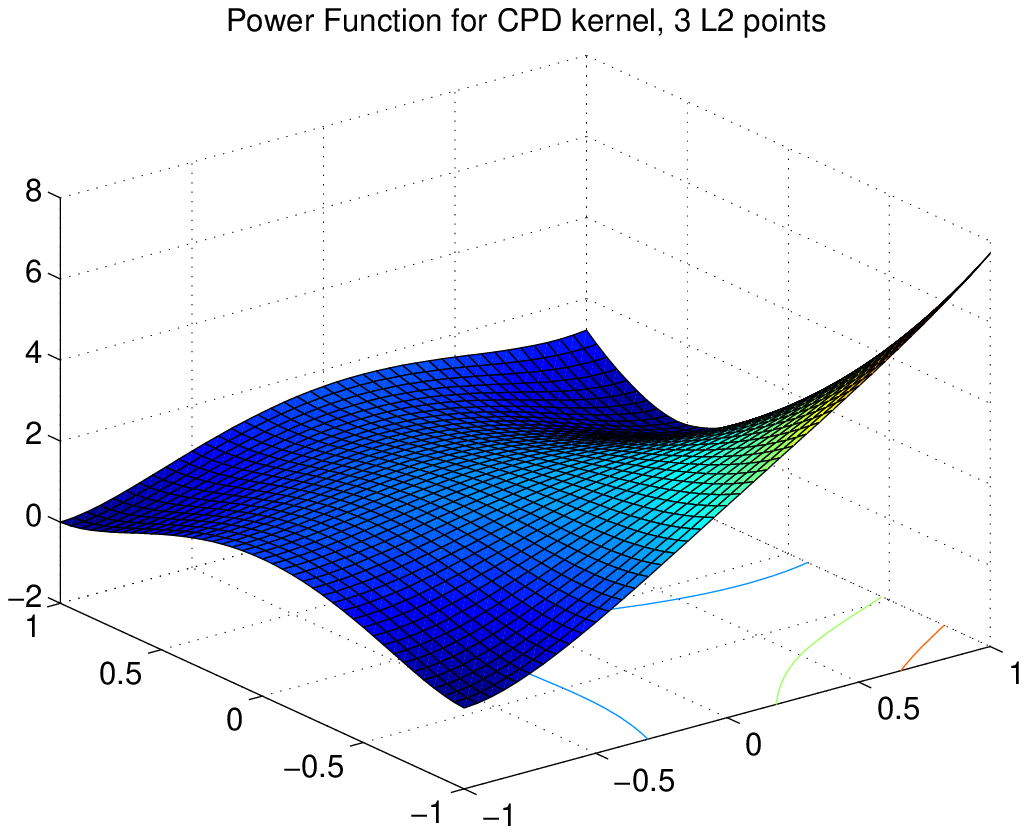} 
\end{center}
  \caption{Points of a unisolvent set $X$, the centred
    modified kernel, and the Power
  Function based on $X$, for the modified CPD kernel of thin-plate splines, $L_2(X)$ startup
  \RSlabel{FigIntL2TPS}}
\end{figure}
\FloatBarrier
\subsection{Interpolation Case, Power, \M startup}\RSlabel{SecExaIntPowMatern}
We use the associated \M kernel at scale 100
to generate a single point
(top left of Figure \RSref{FigIntMaternPow}). All the rest is similar to the
other cases.
\begin{figure}[hbt]
  \begin{center}
\includegraphics[width=3.0cm,height=3.0cm]{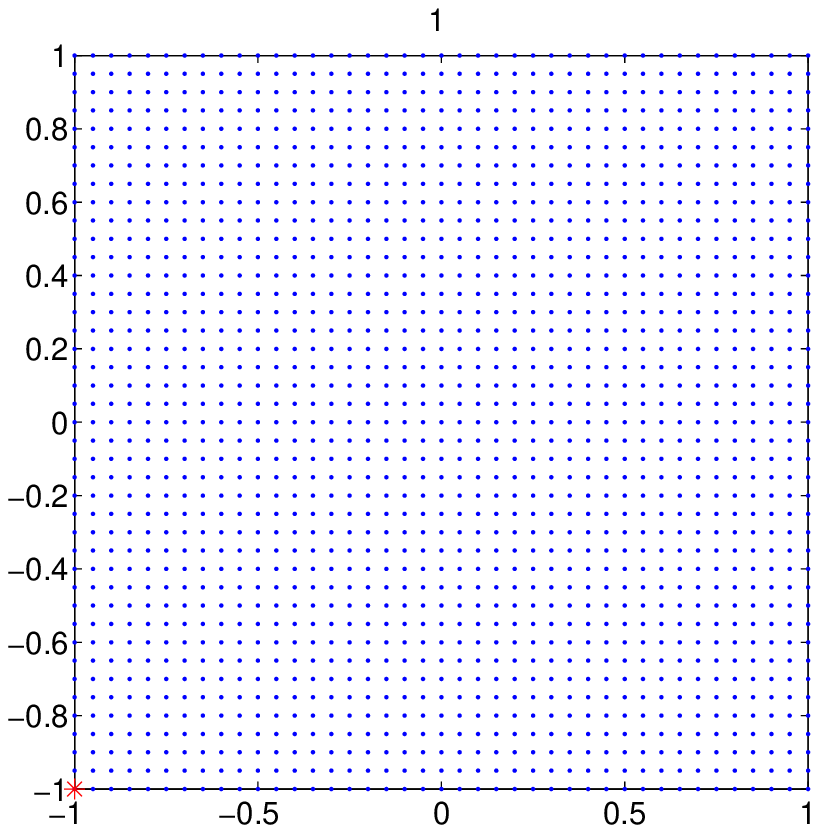} 
\includegraphics[width=3.0cm,height=3.0cm]{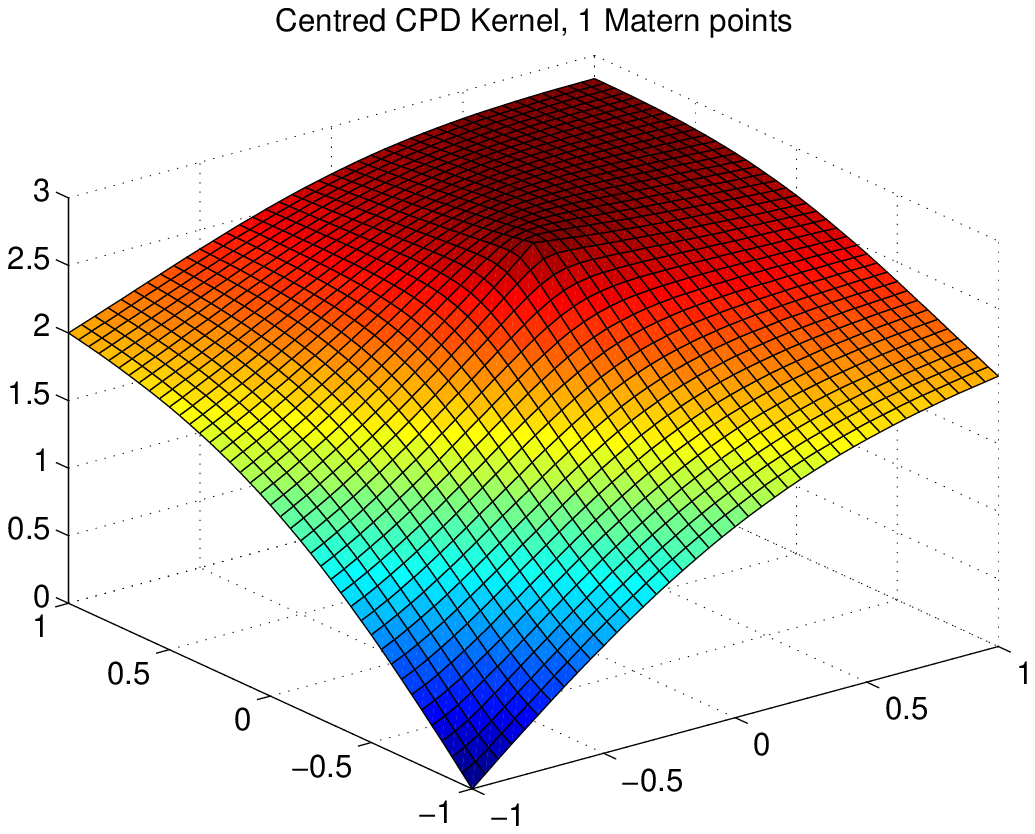} 
\includegraphics[width=3.0cm,height=3.0cm]{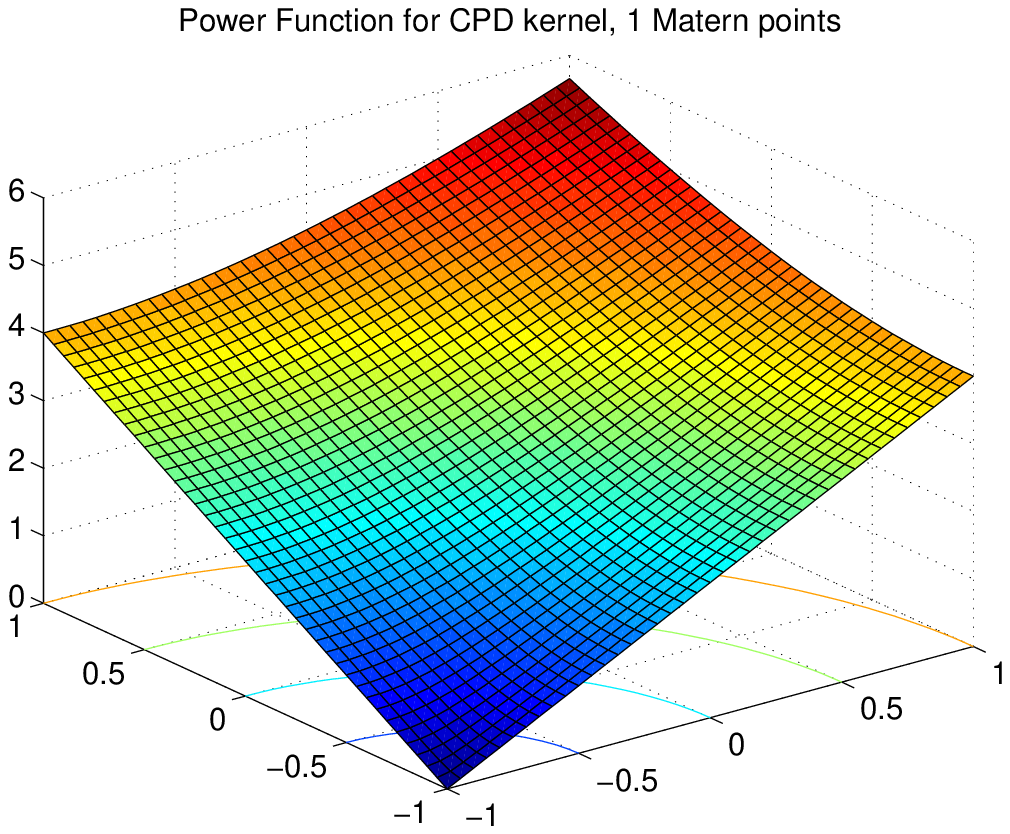} 
\end{center}
\caption{Points of a unisolvent set $X$, the centred modified kernel, and the Power
  Function based on $X$, for the modified CPD kernel of the power, \M startup
  \RSlabel{FigIntMaternPow}}
\end{figure}
\begin{figure}[hbt]
  \begin{center}
\includegraphics[width=3.0cm,height=3.0cm]{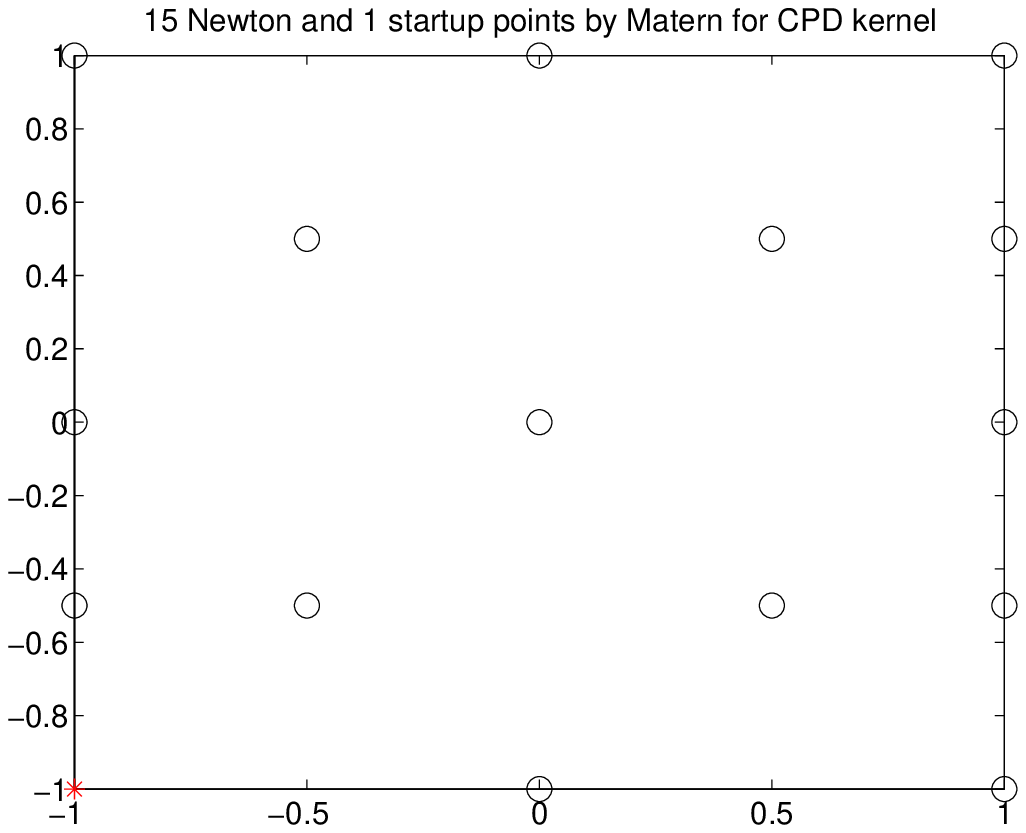} 
\includegraphics[width=3.0cm,height=3.0cm]{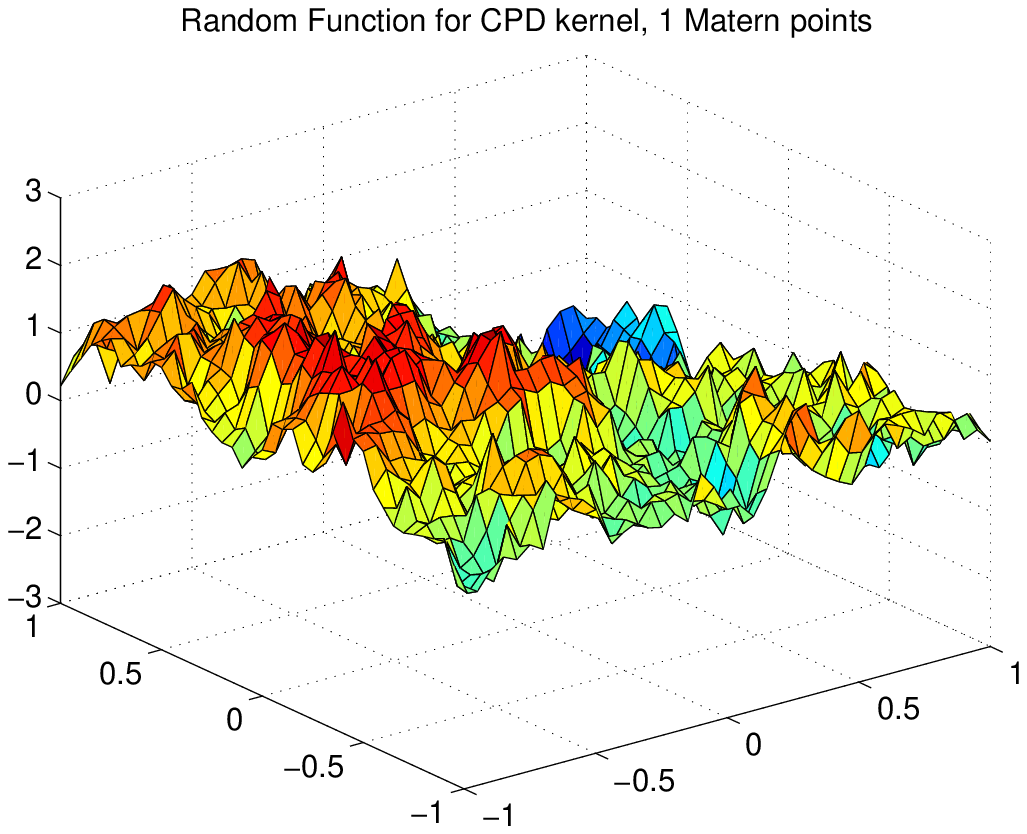} 
\includegraphics[width=3.0cm,height=3.0cm]{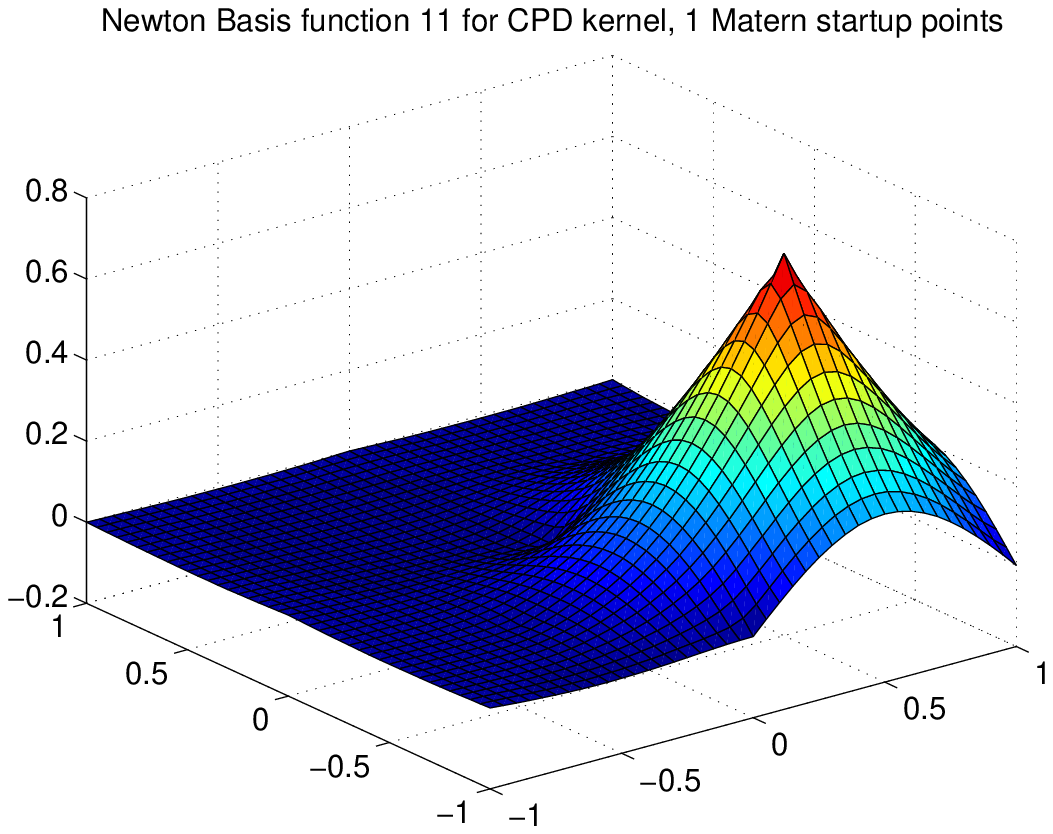} 
\end{center}
\caption{Points of a Newton expansion, a random function, and a Newton basis
  function for the modified CPD kernel of the power, \M startup
  \RSlabel{FigIntMaternPow2}}
\end{figure}
\begin{figure}[hbt]
\begin{center}
\includegraphics[width=3.0cm,height=3.0cm]{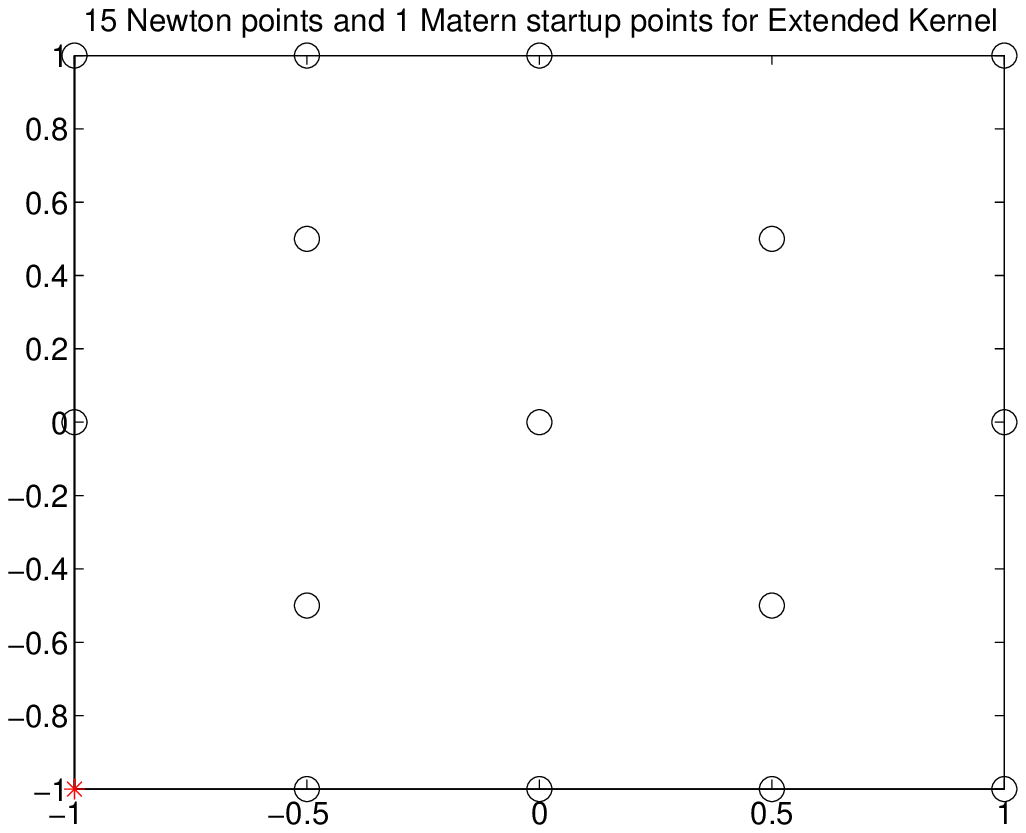} 
\includegraphics[width=3.0cm,height=3.0cm]{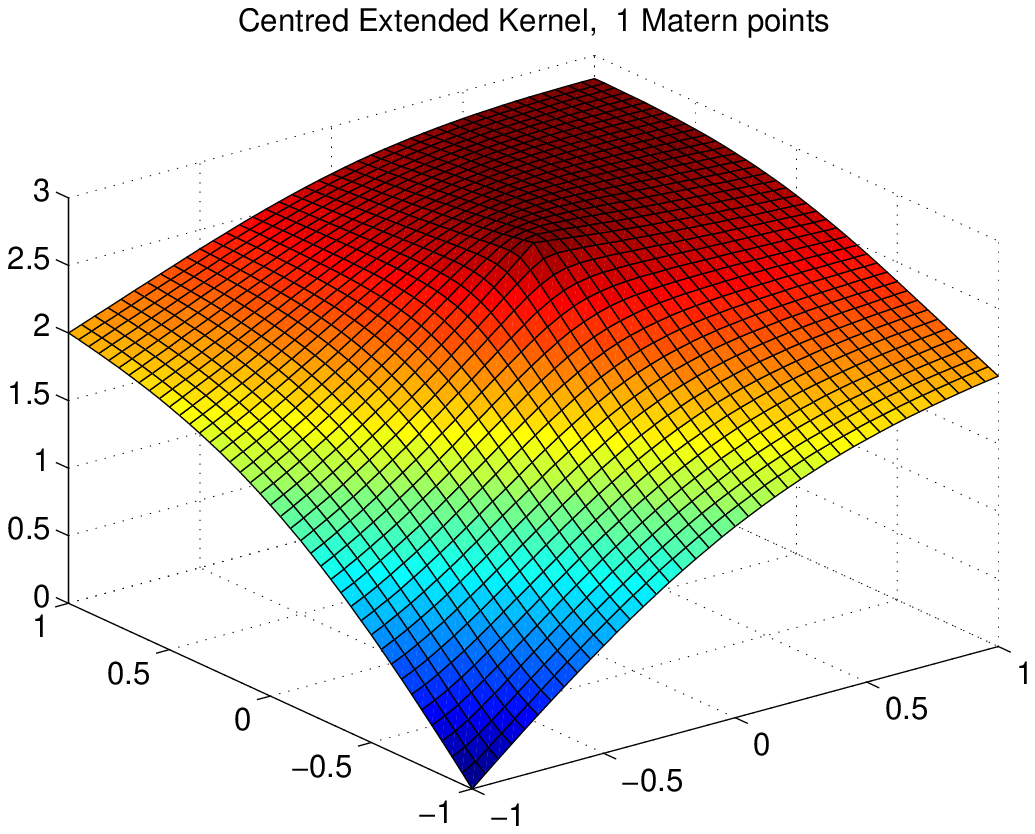} 
\includegraphics[width=3.0cm,height=3.0cm]{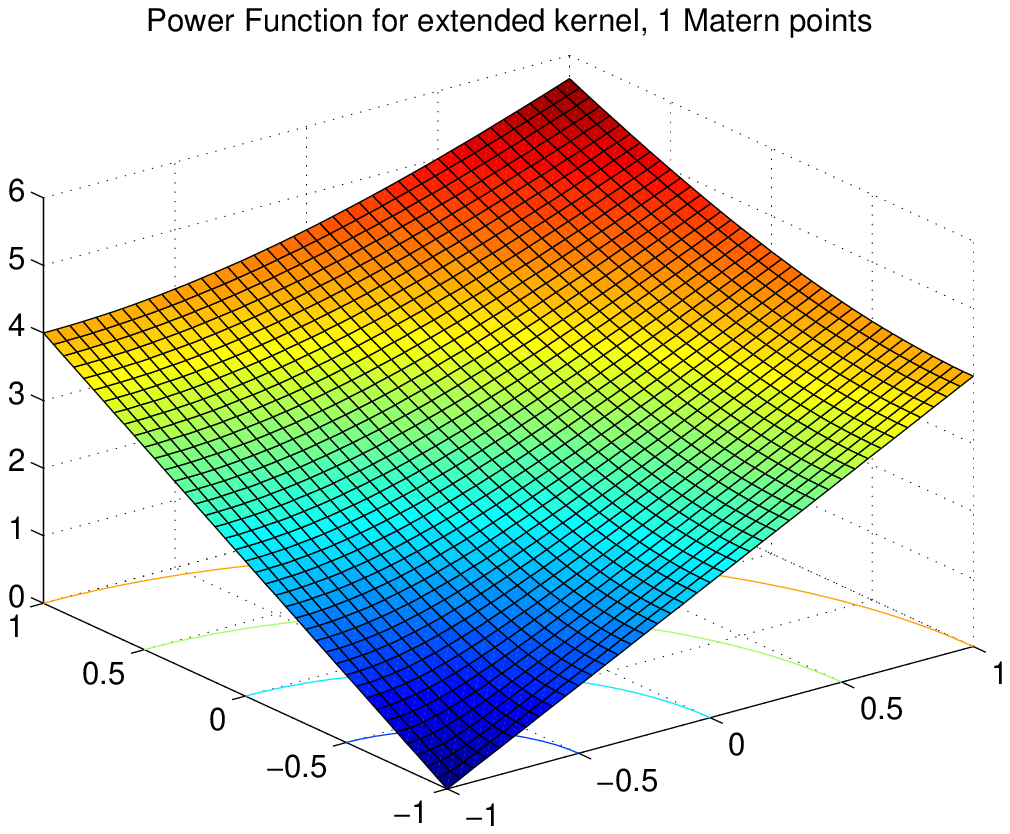} 
\end{center}
\caption{Points of a Newton expansion, the centered kernel, and the Power
  Function for the extended kernel of the power, \M startup
  \RSlabel{FigIntExtMaternPow}}
\end{figure}
\begin{figure}[hbt]
  \begin{center}
\includegraphics[width=3.0cm,height=3.0cm]{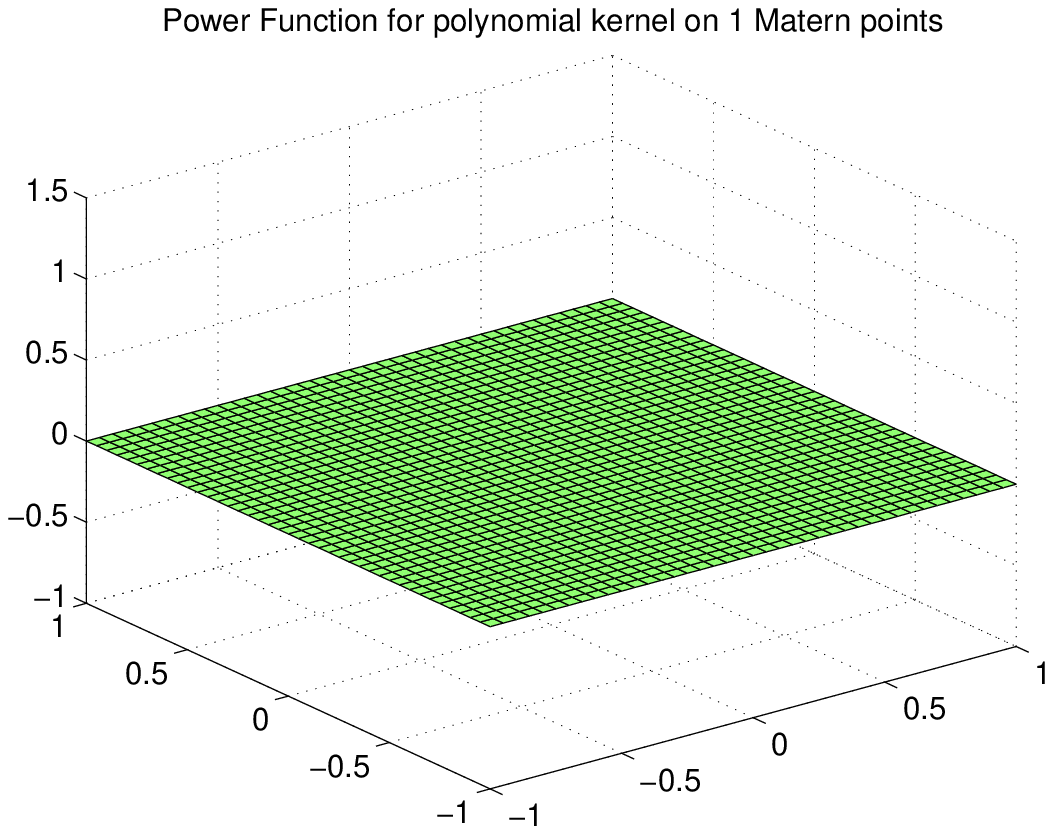} 
\includegraphics[width=3.0cm,height=3.0cm]{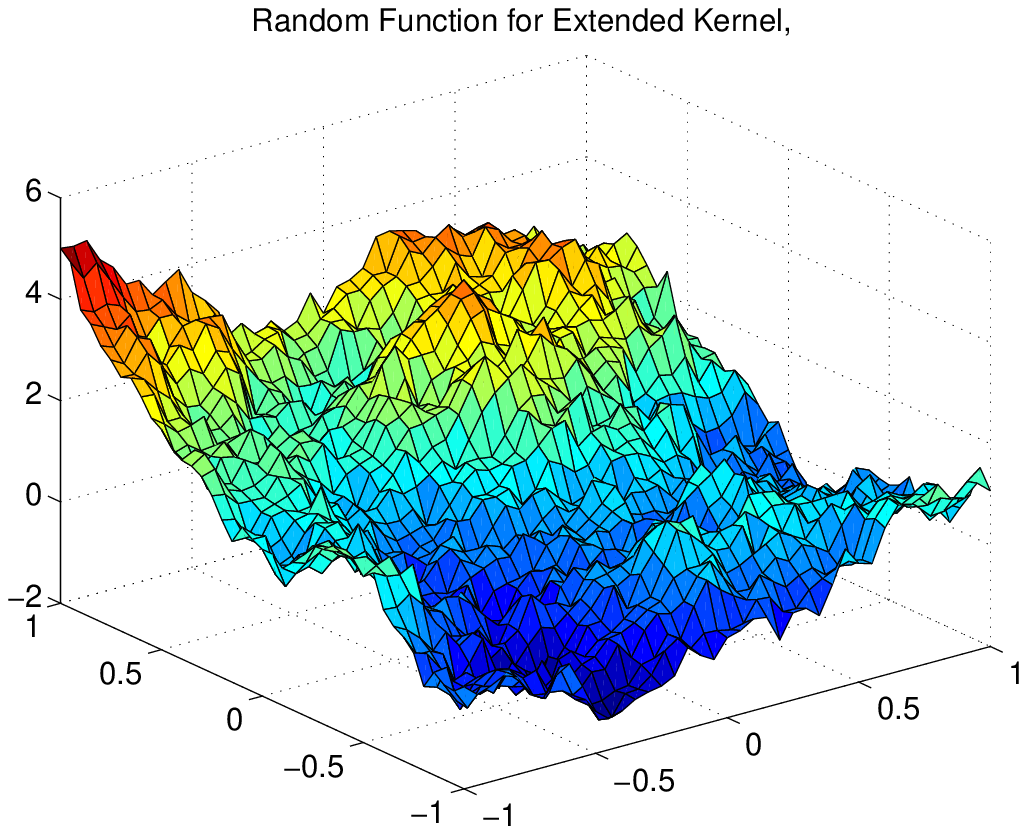} 
\includegraphics[width=3.0cm,height=3.0cm]{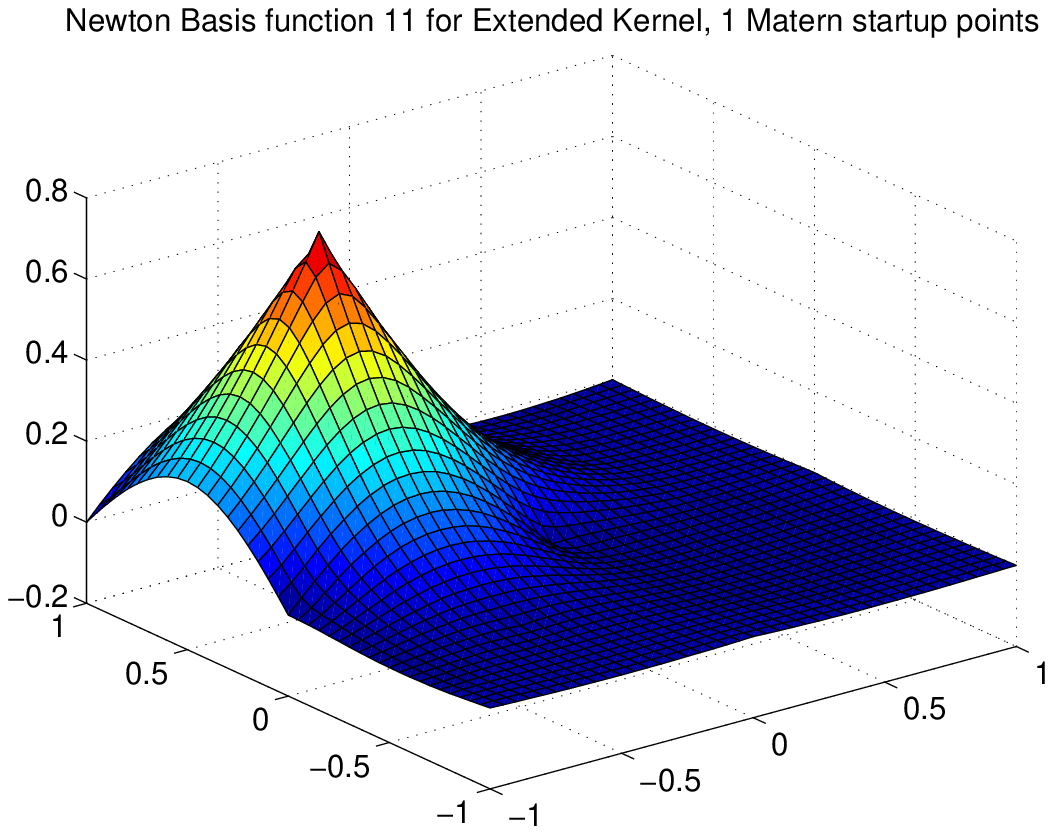} 
\end{center}
\caption{The polynomial Power Function, a random function, and a Newton basis
  function for the extended kernel of the power, \M startup, $Q=10,\,n=25$
  \RSlabel{FigIntExtMaternPow2}}
\end{figure}
\FloatBarrier
\subsection{Interpolation Case, Power, $L_2(X)$ startup}\RSlabel{SecExaIntPowL2}
Here, the  $L_2(X)$ method produces the same starting point as the \M startup,
and then all plots are the same, except for the random function, of course.
\subsection{Approximation Case, $r^4\log r$, \M startup}\RSlabel{SecAppMaTP4}
A final example shows part of the figures for the extended kernel of $r^4\log r$
under \M startup on 25 points for $Q=10$.
\begin{figure}[hbt]
  \begin{center}
\includegraphics[width=3.0cm,height=3.0cm]{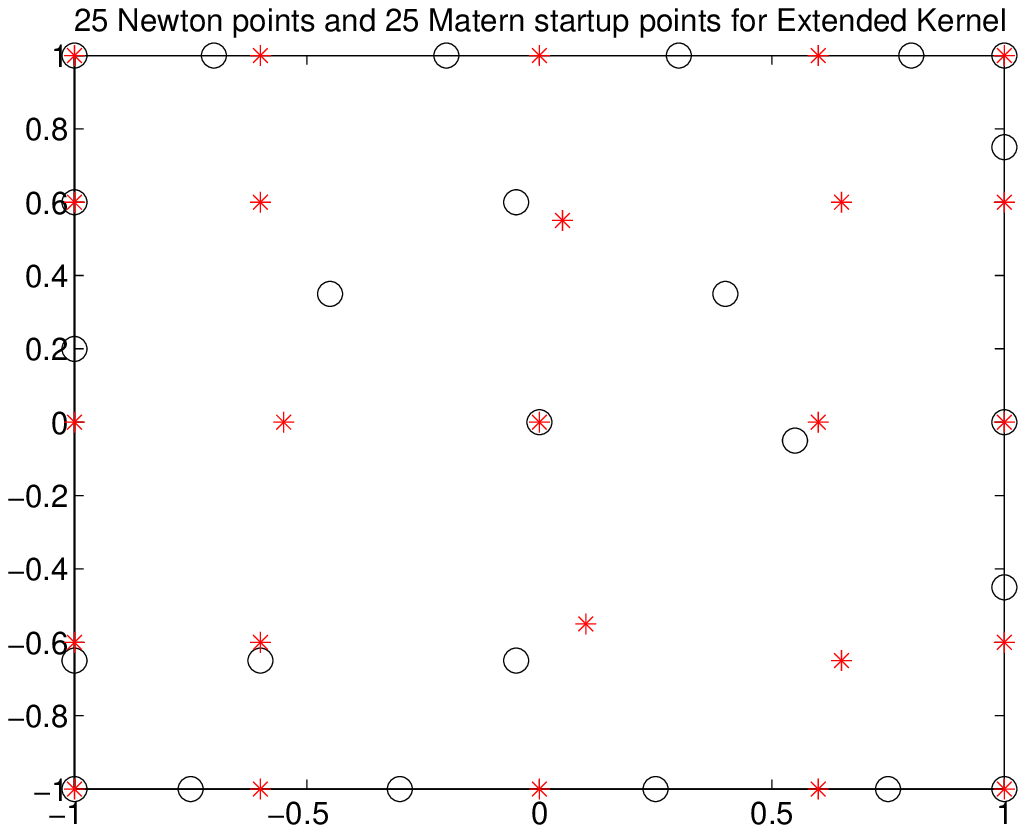} 
\includegraphics[width=3.0cm,height=3.0cm]{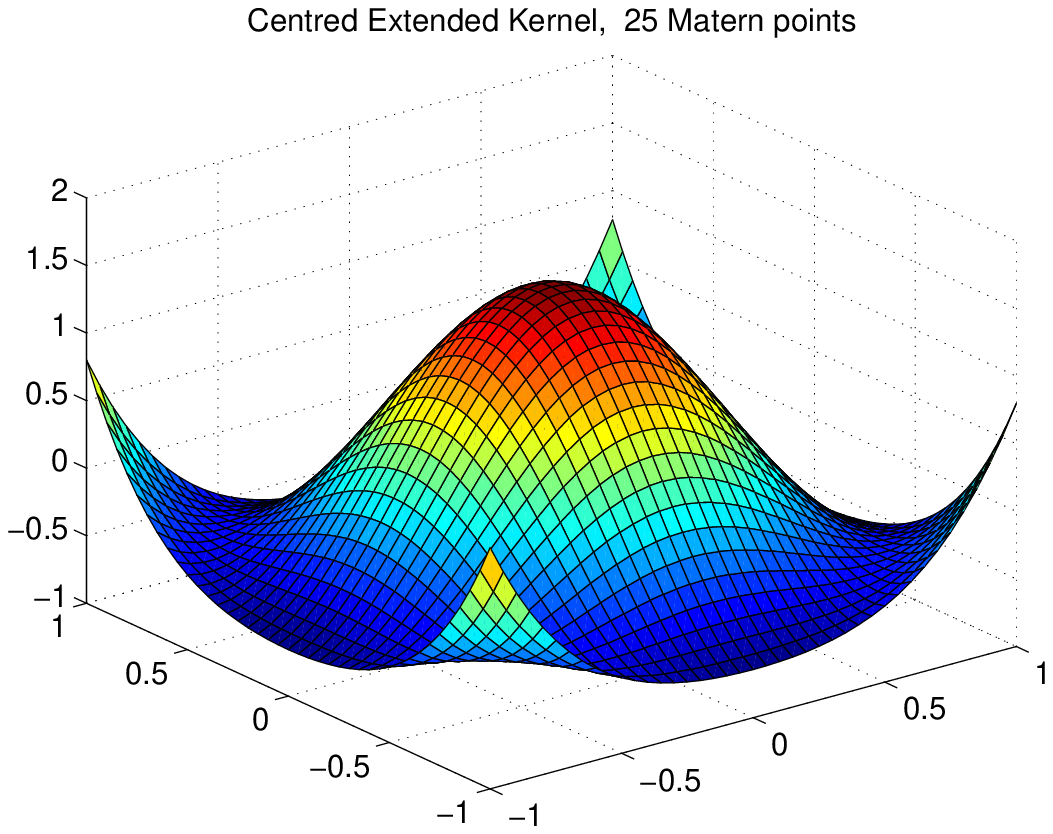} 
\includegraphics[width=3.0cm,height=3.0cm]{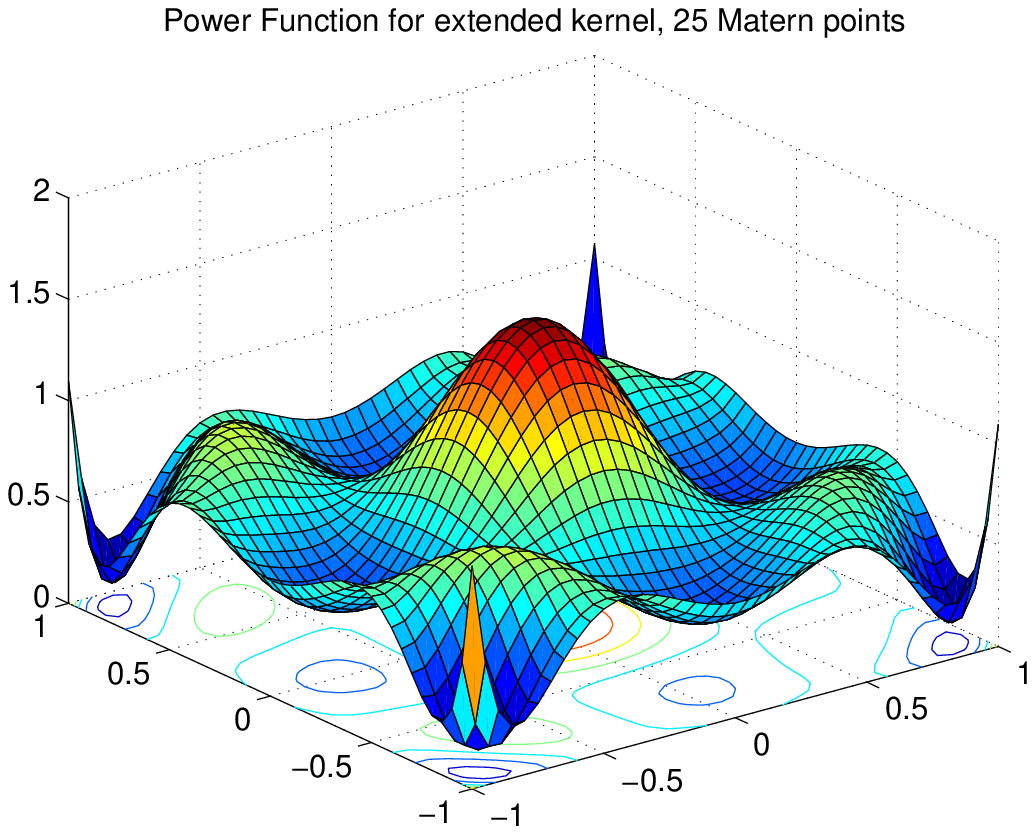} 
\end{center}
\caption{Points of a Newton expansion, the centered kernel, and the Power
  Function for the extended kernel of $r^4\log r$, \M startup
  \RSlabel{FigAppExtMaternTP4}}
\end{figure}
\FloatBarrier

\section{Conclusions and Open Problems}\RSlabel{SecConPro}
Polyharmonic kernels cannot be covariance functions of random fields.
But they allow modifications that are pointwise defined positive semidefinite
kernels. By Newton expansions, they allow to define random fields that
have them as covariances, and a correspondent construction of paths
as random functions. The kernel modifications come in two versions
depending on the chosen polynomial projector.
If it is interpolatory on a minimal unisolvent subset $\Xi$, the modified kernel
is zero on $\Xi$ and behaves like the covariance of a random field conditioned
to $\Xi$. Then the polynomial ``trend'' is visibly
separated from the kernel-dependent
theory. If the projector is chosen like in Kriging as an $L_2(X)$
projector, the ``conditioning to $\Pmd$'' is not directly visible.
Instead, applying the polynomial projector to the random field or path,
and evaluating at $X$ would give zero almost surely. But a suitable
polynomial kernel based on approximation in $L_2(X)$
by polynomials can be added, and then this {\em extended} kernel
is the one that gives the correct probabilistic background of Kriging. 
\biglf
Some questions remain open here:
\begin{itemize}
\item Can unisolvence of the sets generated via Newton expansions
  of the associated \M kernels be proven?.
\item How close come the first $Q$ Newton basis functions in the associated \M
  case to polynomials?
\item Other projectors may be worth investigating besides
  \eref{eqKXxy}, e.g. via polynomial approximation in $L_2(\Omega)$. 
\item Do multivariate orthogonal polynomials as sketched in Section
  \RSref{SecChoUni} have a general and useful theory?
  \item Same for the Christoffel-Darboux kernel in \eref{eqKQxy}. 
\item Does the convergence of the Kriging variance \eref{eqKnPi} to zero
  behave like $n^{-\frac{2q-d}{d}}$ for polyharmonics $H_{q,d}$,
  based on the simple scaling behaviour $P^2_{hX}(hx)=h^{2q-d}P^2_X(x)$
  of Power Functions due to dilation-invariance?
  \item Does the  ``conditioning to
    polynomials'' of the approximation approach have a much wider scope?
    \item What is the extension to  the vector-valued case with matrix-valued
      kernels? 
\end{itemize} 
\bibliographystyle{plain}

\end{document}